\documentclass[12pt,a4paper]{article}

\usepackage[T1]{fontenc}
\usepackage[utf8]{inputenc}
\usepackage[english]{babel}

\usepackage[tbtags]{amsmath}
\usepackage{amsfonts,amssymb}
\usepackage{amsthm}
\numberwithin{equation}{section}

\usepackage{geometry}
\usepackage{hyperref}
\hypersetup{colorlinks=true,linkcolor=blue,citecolor=blue,urlcolor=blue}

\theoremstyle{plain}
\newtheorem{theorem}{Theorem}[section]
\newtheorem{lemma}[theorem]{Lemma}

\newtheorem{corollary}[theorem]{Corollary}

\theoremstyle{definition}
\newtheorem{definition}[theorem]{Definition}

\theoremstyle{remark}
\newtheorem{remark}[theorem]{Remark}

\DeclareMathOperator{\sgn}{sgn}
\newcommand{\R}{\mathbb{R}}
\title{\textbf{On the relation between integral estimates of the first derivative and uniform estimates of functions in Sobolev spaces}\thanks{This work was financially supported by the Russian Science Foundation, grant no.~25-11-00304.}}
\author{T.\,A.~Garmanova\thanks{Lomonosov Moscow State University, e-mail: garmanovata@gmail.com}}
\date{}

\begin{document}

\maketitle

\begin{abstract}
We study the relation between the sharp constants in two inequalities for functions in the Sobolev space $\mathring W^n_p[0,1]$ with Dirichlet boundary conditions, namely, the estimate of the integral norm of the first derivative and the uniform estimate of the function itself in terms of the $L_p$-norm of the derivative of order $n$. It is proved that for all $n\geq2$ and $1\leq p\leq\infty$ the first constant is exactly twice the second one, which confirms a conjecture stated earlier in the survey by A.~I.~Nazarov and A.~P.~Shcheglova. For $1<p<\infty$ it is shown that the extremal is unique up to a multiplicative constant, is even with respect to the midpoint of the interval and coincides with the extremal of the second problem, and that the maximum of the best constant in the pointwise estimate is attained only at the midpoint of the interval. The proof relies on a dual description of the constants in terms of the best approximation of splines of a special form by polynomials and on a comparison of solutions of the Euler--Lagrange equation by counting sign changes.
\end{abstract}


\bigskip

\section{Introduction}\label{sec:intro}

For $n\in\mathbb N$ and $1\leq p\leq\infty$ consider the space $\mathring W^n_p[0,1]$ of functions $f\in W^n_p[0,1]$ satisfying the Dirichlet boundary conditions $f^{(j)}(0)=f^{(j)}(1)=0$, $j=0,\dots,n-1$, with the norm $\|f\|_{\mathring W^n_p[0,1]}:=\|f^{(n)}\|_{L_p[0,1]}$, which is equivalent to the standard norm of the Sobolev space. For $0\leq k\leq n-1$ and $1\leq q\leq\infty$ denote by $\Lambda_{n,k,p,q}$ the best constant in the inequality
\begin{equation}\label{eq:Lambda-def}
\|f^{(k)}\|_{L_q[0,1]}\leq\Lambda_{n,k,p,q}\|f^{(n)}\|_{L_p[0,1]}\qquad\forall f\in\mathring W^n_p[0,1],
\end{equation}
that is, the norm of the embedding operator $J_{n,k,p,q}\colon\mathring W^n_p[0,1]\hookrightarrow\mathring W^k_q[0,1]$.

The problem of finding the sharp embedding constants $\Lambda_{n,k,p,q}$ and describing the extremals, that is, the functions for which equality is attained in inequality \eqref{eq:Lambda-def}, has a rather long history. A detailed survey of both classical and recent results on sharp embedding constants for Sobolev spaces on an interval is given in \cite{NazarovShcheglova2024}. The best-studied case is $q=\infty$, in which inequality \eqref{eq:Lambda-def} reduces, for each $a\in[0,1]$, to the pointwise estimate
\begin{equation}\label{eq:A-def}
|f^{(k)}(a)|\leq A_{n,k,p}(a)\,\|f^{(n)}\|_{L_p[0,1]}\qquad\forall f\in\mathring W^n_p[0,1]
\end{equation}
with the best constant $A_{n,k,p}(a)$, so that $\Lambda_{n,k,p,\infty}=\sup\limits_{a\in[0,1]}A_{n,k,p}(a)$. It was shown in \cite{GarmSh5} that for all $1<p<\infty$ the function $A_{n,k,p}$ can be expressed in terms of the best approximation of a truncated power by polynomials, namely,
\begin{equation}\label{eq:A-repr}
A_{n,k,p}(a)=\inf_{u\in\mathcal P_{n-1}}\bigl\|S_{n,k}(\,\cdot\,,a)-u\bigr\|_{L_{p'}[0,1]},\qquad S_{n,k}(x,a):=\frac{(a-x)_+^{n-k-1}}{(n-k-1)!},
\end{equation}
where $\mathcal P_{n-1}$ is the space of polynomials of degree at most $n-1$ and $1/p+1/p'=1$. For $p=2$ the function $A_{n,0,2}$ was found explicitly in \cite{Kalyabin2010}, where, in particular, the constant $\Lambda_{n,0,2,\infty}$ was computed, and the functions $A_{n,k,2}$ for all $k$ were expressed in terms of hypergeometric functions in \cite{Garmanova2021}. It was proved in \cite{GarmanovaSheipak2021} that for even $k$ the function $A_{n,k,2}$ attains its maximum at the point $a=1/2$. For $p=\infty$ and $k=0$ it was established in \cite{KazimirovSheipak2024} that the function $A_{n,0,\infty}$ attains its maximum at the point $a=1/2$.

In the present paper we consider the relation between the constant $\Lambda_{n,0,p,\infty}$ and the constant $\Lambda_{n,1,p,1}$ in the inequality
\begin{equation}\label{eq:main-ineq}
\|f'\|_{L_1[0,1]}\leq\Lambda_{n,1,p,1}\|f^{(n)}\|_{L_p[0,1]}\qquad\forall f\in\mathring W^n_p[0,1].
\end{equation}
For $n=2$ both constants are known explicitly for all $p$ and are related by the equality $\Lambda_{2,1,p,1}=2\Lambda_{2,0,p,\infty}$ (see \cite[Remark 4.13]{NazarovShcheglova2024}). This motivated the following conjecture, stated in the survey \cite[Conjecture 2]{NazarovShcheglova2024}: for all $n\geq2$ and $1\leq p\leq\infty$ the equality
$$
\Lambda_{n,1,p,1}=2\Lambda_{n,0,p,\infty}
$$
holds, and the corresponding extremal functions coincide and are even with respect to $x=1/2$. The case $q=1$, to which the constant $\Lambda_{n,1,p,1}$ belongs, has been studied much less than the case $q=\infty$. Apart from the case $n=2$, for $p=2$ the constant $\Lambda_{n,0,2,1}$ and the extremal are known explicitly (they were found in \cite{Hindov2025}), and in \cite{GarmanovaKazimirov2026} for all $1\leq p\leq\infty$ the constant $\Lambda_{n,0,p,1}$ was expressed in terms of the norm of the polynomial deviating least from zero in $L_{p'}[0,1]$ and the symmetry of the extremal with respect to the midpoint of the interval was proved.

The aim of this paper is to prove this conjecture for all $n\geq2$ and $1<p<\infty$ and to describe the extremals of problem \eqref{eq:main-ineq}. The main result of the paper is the following.

\begin{theorem}\label{thm:intro}
Let $n\geq2$ and $1<p<\infty$. Then
$$
\Lambda_{n,1,p,1}=2\Lambda_{n,0,p,\infty},
$$
the function $A_{n,0,p}$ has a unique maximum point $a=1/2$ on $[0,1]$, and the corresponding extremal functions coincide, are unique up to a multiplicative constant and are even with respect to $x=1/2$. Moreover, an extremal is given by the function $\hat f$ for which
$$
\hat f^{(n)}(x)=\bigl|S_{n,0}(x,1/2)-\hat u(x)\bigr|^{p'-1}\sgn\bigl(S_{n,0}(x,1/2)-\hat u(x)\bigr),
$$
where $\hat u$ is the polynomial of best approximation to the function $S_{n,0}(\,\cdot\,,1/2)$ in $L_{p'}[0,1]$ by polynomials in $\mathcal P_{n-1}$.
\end{theorem}

For $p=1$ and $p=\infty$ the equality $\Lambda_{n,1,p,1}=2\Lambda_{n,0,p,\infty}$ also holds and the function $A_{n,0,p}$ attains its maximum at the point $a=1/2$ (Theorem \ref{thm:corners}). For $p=\infty$ the extremal of inequality \eqref{eq:Lambda-def} with $k=0$ and $q=\infty$ is unique up to a multiplicative constant, is even with respect to $x=1/2$ and is also an extremal of inequality \eqref{eq:main-ineq} (Theorem \ref{thm:pinf}). For $p=1$ the sharp constants need not be attained in the Sobolev space, but if the right-hand sides of the inequalities are understood in the sense of measures, then there exists a function that is even with respect to $x=1/2$ and is an extremal of both inequalities (Theorem \ref{thm:pone}). Thus the conjecture is completely proved for $1<p<\infty$, while for $p=1$ and $p=\infty$ we prove the equality of the constants and the existence of a common even extremal.

The statement that for all $1<p<\infty$ the function $A_{n,0,p}$ has a unique maximum point is itself a new result. It implies that the extremal of the problem $(n,0,p,\infty)$ is even with respect to $x=1/2$ (see \cite[Remark 4.5]{NazarovShcheglova2024}), which confirms the general conjecture on the symmetry of extremals from \cite[Conjecture 1]{NazarovShcheglova2024} in the case $k=0$, $q=\infty$. Moreover, in \cite{Sheipak2022} the constants $\Lambda_{n,0,1,\infty}$ for $n\leq6$ were computed under the assumption that the maximum of the function $A_{n,0,1}$ is attained at the midpoint of the interval, and Theorem \ref{thm:corners} removes this assumption.

The proof of Theorem \ref{thm:intro} is based on a dual description of the constant $\Lambda_{n,1,p,1}$. The substitution $g=f'$ and the duality between $L_p[0,1]$ and $L_{p'}[0,1]$ lead to the knot form of the problem (Theorem \ref{thm:knot}), in which the quantity $\Lambda_{n,1,p,1}/2$ is equal to the supremum, over all knot configurations $0<a_1<\dots<a_N<1$, of the best approximation in $L_{p'}[0,1]$ of the spline
$$
\sum_{j=1}^N(-1)^{j-1}S_{n,0}(\,\cdot\,,a_j)
$$
by polynomials in $\mathcal P_{n-1}$, whereas by representation \eqref{eq:A-repr} the constant $\Lambda_{n,0,p,\infty}$ is the same supremum over splines with a single knot. The inequality $\Lambda_{n,1,p,1}\geq2\Lambda_{n,0,p,\infty}$ follows immediately from this representation, and the proof of the reverse inequality occupies the main part of the paper.

The paper is organized as follows. In Section \ref{sec:dual} we prove the duality lemmas and the knot form of the problem, as well as the lower bound $\Lambda_{n,1,p,1}\geq2\Lambda_{n,0,p,\infty}$. In Section \ref{sec:sign} we study the properties of the number of essential sign changes of a function, and in Section \ref{sec:euler} we study the Euler--Lagrange equation, introduce the notion of a normalized solution of the canonical system and investigate its properties. In Section \ref{sec:family} we construct a family of first-level solutions and study the limiting behavior of its indices, and the comparison theorems and the symmetry of first-level spectral solutions are proved in Section \ref{sec:cone}. Section \ref{sec:main} contains the proof of the Nazarov--Shcheglova conjecture for $1<p<\infty$. Finally, in Section \ref{sec:corners} the equality $\Lambda_{n,1,p,1}=2\Lambda_{n,0,p,\infty}$ is extended to the cases $p=1$ and $p=\infty$ by passing to the limit with respect to the exponent $p$. The question of the uniqueness of the extremal for $p\in\{1,\infty\}$ remains open.

\section{The knot form of the problem}\label{sec:dual}

Throughout what follows we assume that $n\geq2$, $1<p<\infty$ and $1/p+1/p'=1$. For $s>1$ we write $(h)_{(s)}:=|h|^{s-1}\sgn h$. The map $x\mapsto(x)_{(p)}$ is odd, strictly increasing on $\R$ and continuous, and the map $x\mapsto(x)_{(p')}$ is its inverse. We also write $\Lambda:=\Lambda_{n,1,p,1}$ and $S_a(x):=S_{n,0}(x,a)=(a-x)_+^{n-1}/(n-1)!$, $a\in[0,1]$, so that $S_1(x)=(1-x)^{n-1}/(n-1)!$ is a polynomial of degree $n-1$.

Consider the subspace of the space $\mathring W_p^{n-1}[0,1]$
$$
V := \Bigl\{g\in\mathring W_p^{n-1}[0,1]:\ \int_0^1g(x)\,dx=0\Bigr\}
$$
and the sets
$$
\mathcal W:=\bigl\{g\in\mathring W^{n-1}_p[0,1]:\ \|g^{(n-1)}\|_p\leq1\bigr\},\qquad \mathcal V:=\mathcal W\cap V.
$$

\begin{lemma}\label{VLamrep}
The map $f\mapsto f'$ is a bijection of the space $\mathring W^n_p[0,1]$ onto the subspace $V$, and
$$
\Lambda = \sup_{g\in\mathcal V}\|g\|_1 .
$$
\end{lemma}
\begin{proof}
Let $f\in\mathring W^n_p[0,1]$ and define $g:=f'$. The conditions $f^{(j)}(0)=f^{(j)}(1)=0$, $j=1,\dots,n-1$, mean that $g^{(j)}(0)=g^{(j)}(1)=0$ for $j=0,\dots,n-2$, that is, $g\in\mathring W^{n-1}_p[0,1]$, and $f(0)=f(1)=0$ implies that $\int_0^1g(x)\,dx=0$. Conversely, if $g\in V$, then the function $f(x):=\int_0^xg(t)\,dt$ belongs to $W^n_p[0,1]$, $f(0)=0$, $f(1)=\int_0^1g(x)\,dx=0$ and $f^{(j)}=g^{(j-1)}$ for $j=1,\dots,n$, so that $f\in\mathring W^n_p[0,1]$, and $f$ is the unique function in $\mathring W^n_p[0,1]$ with $f'=g$. Moreover, $f^{(n)}=g^{(n-1)}$ and $\|f'\|_1=\|g\|_1$, which gives the equality for $\Lambda$.
\end{proof}

\begin{lemma}\label{lem:jets}
Let $h\in L_p[0,1]$ and
$$
g(x):=\int_0^x\frac{(x-t)^{n-2}}{(n-2)!}\,h(t)\,dt .
$$
Then $g\in\mathring W^{n-1}_p[0,1]$ if and only if $h\perp\mathcal P_{n-2}$, and $g\in V$ if and only if $h\perp\mathcal P_{n-1}$. Conversely, any function $g\in\mathring W^{n-1}_p[0,1]$ has this form with $h=g^{(n-1)}$. Moreover, for any $g\in\mathring W^{n-1}_p[0,1]$ and $\omega\in L_\infty[0,1]$
\begin{equation}\label{eq:dualJ}
\int_0^1\omega(x)g(x)\,dx=\int_0^1\varphi(x)g^{(n-1)}(x)\,dx,\qquad
\varphi(x):=\int_x^1\frac{(t-x)^{n-2}}{(n-2)!}\,\omega(t)\,dt .
\end{equation}
\end{lemma}

\begin{proof}
If $h\perp\mathcal P_{n-2}$, then $g\in\mathring W^{n-1}_p[0,1]$ by \cite[Proposition 3]{GarmSh5}. Similarly, if $h\perp\mathcal P_{n-1}$, then by the same proposition the function $f(x):=\int_0^x(x-t)^{n-1}h(t)\,dt/(n-1)!$ belongs to $\mathring W^n_p[0,1]$, and $g=f'\in V$ by Lemma \ref{VLamrep}. Conversely, any function $g\in\mathring W^{n-1}_p[0,1]$ coincides with the integral of the above form with $h=g^{(n-1)}$, and integration by parts using the boundary conditions gives
$$
\int_0^1u(x)g^{(n-1)}(x)\,dx=(-1)^{n-1}\int_0^1u^{(n-1)}(x)g(x)\,dx=0,\qquad u\in\mathcal P_{n-2},
$$
and for $g\in V$ the last equality also holds for $u\in\mathcal P_{n-1}$, since in this case $u^{(n-1)}$ is a constant. Finally, since $\varphi^{(j)}(1)=0$ for $j=0,\dots,n-2$ and $\varphi^{(n-1)}=(-1)^{n-1}\omega$ a.e., identity \eqref{eq:dualJ} is obtained by integration by parts using the boundary conditions.
\end{proof}

Since $1<p'<\infty$, for any function $\varphi\in L_{p'}[0,1]$ and any finite-dimensional subspace $\mathcal P\subset L_{p'}[0,1]$, where $\mathcal P=\mathcal P_{n-1}$ or $\mathcal P=\mathcal P_{n-2}$, there exists a unique element of best approximation $\hat u\in\mathcal P$, that is, a polynomial satisfying the condition $\|\varphi-\hat u\|_{p'}=\inf\limits_{u\in\mathcal P}\|\varphi-u\|_{p'}$ (see \cite[Ch.~I, Corollaries 2.2 and 3.5]{Singer}). The difference $E(\varphi):=\varphi-\hat u$ will be called the error of best approximation. A polynomial $u\in\mathcal P$ is an element of best approximation to the function $\varphi$ if and only if $(\varphi-u)_{(p')}\perp\mathcal P$ (see \cite[Ch.~I, Theorem 1.11]{Singer}), in particular, $(E(\varphi))_{(p')}\perp\mathcal P$.

\begin{lemma}\label{lem:dual}
Let $\omega\in L_\infty[0,1]$ and
$$
\varphi(x):=\int_x^1\frac{(t-x)^{n-2}}{(n-2)!}\,\omega(t)\,dt .
$$
Then
$$
\sup_{g\in\mathcal W}\int_0^1\omega(x)g(x)\,dx=\inf_{u\in\mathcal P_{n-2}}\|\varphi-u\|_{p'},\qquad
\sup_{g\in\mathcal V}\int_0^1\omega(x)g(x)\,dx=\inf_{u\in\mathcal P_{n-1}}\|\varphi-u\|_{p'}.
$$
Moreover, if $E(\varphi)$ is the error of best approximation to the function $\varphi$ in the space $\mathcal P_{n-2}$ (respectively, $\mathcal P_{n-1}$) and $E(\varphi)\not\equiv0$, then the corresponding supremum is attained at the function
$$
g(x)=\frac{1}{\|E(\varphi)\|_{p'}^{p'-1}}\int_0^x\frac{(x-t)^{n-2}}{(n-2)!}\,\bigl(E(\varphi)\bigr)_{(p')}(t)\,dt,
$$
which belongs to $\mathcal W$ (respectively, $\mathcal V$) and satisfies $\|g^{(n-1)}\|_p=1$, and only at this function.
\end{lemma}
\begin{proof}
Denote by $\mathcal P$ one of the spaces $\mathcal P_{n-2}$, $\mathcal P_{n-1}$ and by $\mathcal X$ the corresponding set $\mathcal W$ or $\mathcal V$. By Lemma \ref{lem:jets} the map $g\mapsto g^{(n-1)}$ is a bijection of the set $\mathcal X$ onto the set $\{h\in L_p[0,1]:\ h\perp\mathcal P,\ \|h\|_p\leq1\}$, and by formula \eqref{eq:dualJ} $\int_0^1\omega g\,dx=\int_0^1\varphi g^{(n-1)}\,dx$. Thus, for $g\in\mathcal X$ and any $u\in\mathcal P$, by H\"older's inequality
$$
\int_0^1\omega(x)g(x)\,dx=\int_0^1\varphi(x)g^{(n-1)}(x)\,dx=\int_0^1\bigl(\varphi(x)-u(x)\bigr)g^{(n-1)}(x)\,dx\leq\|\varphi-u\|_{p'},
$$
hence, taking the supremum over $g\in\mathcal X$ and the infimum over $u\in\mathcal P$, we obtain
$$
\sup_{g\in\mathcal X}\int_0^1\omega(x)g(x)\,dx\leq\inf_{u\in\mathcal P}\|\varphi-u\|_{p'}.
$$

If $E(\varphi)\equiv0$, then $\varphi\in\mathcal P$ and both sides of the inequality are equal to zero. Let $E(\varphi)\not\equiv0$. Then by \cite[Ch.~I, Theorem 1.1]{Singer} there exists a function $h_0\in L_p[0,1]$ such that $\|h_0\|_p=1$, $h_0\perp\mathcal P$ and $\int_0^1E(\varphi)h_0\,dx=\|E(\varphi)\|_{p'}$, and in the space $L_{p'}[0,1]$ such a function is $h_0=\bigl(E(\varphi)\bigr)_{(p')}/\|E(\varphi)\|_{p'}^{p'-1}$ (see \cite[Ch.~I, formula (1.97)]{Singer}). Since $h_0\perp\mathcal P$, we have $\int_0^1\varphi h_0\,dx=\int_0^1E(\varphi)h_0\,dx=\|E(\varphi)\|_{p'}=\inf\limits_{u\in\mathcal P}\|\varphi-u\|_{p'}$. Thus the supremum is attained at the function $g\in\mathcal X$ with $g^{(n-1)}=h_0$. If, on the other hand, the supremum is attained at some function $g\in\mathcal X$, then in the chain
\begin{multline*}
\|E(\varphi)\|_{p'}=\int_0^1\varphi(x)g^{(n-1)}(x)\,dx=\int_0^1E(\varphi)(x)\,g^{(n-1)}(x)\,dx\\
\leq\|E(\varphi)\|_{p'}\|g^{(n-1)}\|_p\leq\|E(\varphi)\|_{p'}
\end{multline*}
all the inequalities become equalities, and for $1<p<\infty$ equality in H\"older's inequality is possible only if $g^{(n-1)}=h_0$, hence by Lemma \ref{lem:jets} $g$ coincides with the function given above.
\end{proof}

For a knot configuration $\mathfrak a=(a_1,\dots,a_N)$, $0<a_1<\dots<a_N<1$, $N\geq1$, define
$$
  R_{\mathfrak a}(x):=\sum_{j=1}^{N}(-1)^{j-1}S_{a_j}(x).
$$
Denote by $\Sigma$ the set of step functions on $[0,1]$ with values $\pm1$ and finitely many jump points. Note that for $a\in[0,1]$
\begin{equation}\label{eq:JS}
\int_x^1\frac{(t-x)^{n-2}}{(n-2)!}\,\chi_{[0,a]}(t)\,dt=\frac{(a-x)_+^{n-1}}{(n-1)!}=S_a(x).
\end{equation}

\begin{theorem}\label{thm:knot}
The following equality holds:
$$
\Lambda = 2\sup_{N\geq 1}\ \sup_{0<a_1<\dots<a_N<1}\ \inf_{u \in \mathcal{P}_{n-1}}\|R_{\mathfrak a}-u\|_{p'} .
$$
\end{theorem}
\begin{proof}
Note that for any function $g\in V$
\begin{equation}\label{eq:L1sup}
\|g\|_1=\sup_{\sigma\in\Sigma}\int_0^1\sigma(x)g(x)\,dx.
\end{equation}
Indeed, if $f(x):=\int_0^xg(t)\,dt$ and $\sigma\in\Sigma$ takes the values $\varepsilon_j\in\{\pm1\}$ on the intervals $(a_j,a_{j+1})$, $j=0,\dots,N$, where $0=a_0<a_1<\dots<a_N<a_{N+1}=1$, then
$$
\int_0^1\sigma(x)g(x)\,dx=\sum_{j=0}^N\varepsilon_j\bigl(f(a_{j+1})-f(a_j)\bigr),
$$
and for $\varepsilon_j=\sgn\bigl(f(a_{j+1})-f(a_j)\bigr)$ this sum is equal to $\sum\limits_{j=0}^N|f(a_{j+1})-f(a_j)|$. Therefore the supremum in equality \eqref{eq:L1sup} is equal to the total variation of the absolutely continuous function $f$ on $[0,1]$, that is, to $\int_0^1|f'(x)|\,dx=\|g\|_1$.

Let $\sigma\in\Sigma$ have jump points $0<a_1<\dots<a_N<1$, $N\geq0$, and the value $\varepsilon\in\{\pm1\}$ on $(0,a_1)$, or on the whole of $(0,1)$ if $N=0$. Consider first the case $N\geq1$ and define $a_0:=0$, $a_{N+1}:=1$. Then the value of $\sigma$ on the interval $(a_{j-1},a_j)$ is $\varepsilon(-1)^{j-1}$ and the jump at the point $a_j$ is $-2\varepsilon(-1)^{j-1}$, that is,
$$
\sigma=\varepsilon\Bigl[1-2\sum_{j=1}^N(-1)^{j-1}\chi_{[a_j,1]}\Bigr]\ \text{ a.e.}
$$
Since $\chi_{[a_j,1]}=1-\chi_{[0,a_j]}$ and $2\sum\limits_{j=1}^N(-1)^{j-1}=1-(-1)^N$, we have
$$
\sigma=\varepsilon\Bigl[(-1)^N+2\sum_{j=1}^N(-1)^{j-1}\chi_{[0,a_j]}\Bigr]\ \text{ a.e.},
$$
and by formula \eqref{eq:JS}
\begin{equation}\label{eq:phisigma}
\int_x^1\frac{(t-x)^{n-2}}{(n-2)!}\,\sigma(t)\,dt=\varepsilon\bigl[(-1)^NS_1(x)+2R_{\mathfrak a}(x)\bigr].
\end{equation}
Since $S_1\in\mathcal P_{n-1}$, by Lemma \ref{lem:dual} applied to the function $\omega=\sigma$,
$$
\sup_{g\in\mathcal V}\int_0^1\sigma(x)g(x)\,dx=\inf_{u\in\mathcal P_{n-1}}\bigl\|\varepsilon\bigl[(-1)^NS_1+2R_{\mathfrak a}\bigr]-u\bigr\|_{p'}=2\inf_{u\in\mathcal P_{n-1}}\|R_{\mathfrak a}-u\|_{p'}.
$$
For $N=0$ the function $\sigma=\varepsilon$ is constant, the integral on the left-hand side of equality \eqref{eq:phisigma} is equal to $\varepsilon S_1\in\mathcal P_{n-1}$, and by the same lemma the supremum is equal to zero. Finally, by Lemma \ref{VLamrep} and the above,
\begin{multline*}
\Lambda=\sup_{g\in\mathcal V}\ \sup_{\sigma\in\Sigma}\int_0^1\sigma(x)g(x)\,dx=\sup_{\sigma\in\Sigma}\ \sup_{g\in\mathcal V}\int_0^1\sigma(x)g(x)\,dx\\
=2\sup_{N\geq1}\ \sup_{0<a_1<\dots<a_N<1}\ \inf_{u\in\mathcal P_{n-1}}\|R_{\mathfrak a}-u\|_{p'}.
\end{multline*}
\end{proof}

By formula \eqref{eq:A-repr} with $k=0$ we have
$$
A_{n,0,p}(a)=\inf_{u\in\mathcal P_{n-1}}\|S_a-u\|_{p'},\qquad \Lambda_{n,0,p,\infty}=\sup_{a\in[0,1]}A_{n,0,p}(a),
$$
hence, since $A_{n,0,p}(0)=A_{n,0,p}(1)=0$, Theorem \ref{thm:knot} immediately gives
\begin{equation}\label{eq:lower}
\Lambda\geq2\Lambda_{n,0,p,\infty}.
\end{equation}

\section{Essential sign changes}\label{sec:sign}

\begin{definition}\label{def:S}
Let $h$ be a measurable function on $[0,1]$. The number of essential sign changes of the function $h$ is the supremum $S(h)\in\{0,1,2,\dots\} \cup\{\infty\}$ of those $m\geq 0$ for which there exist measurable sets $B_0,B_1,\dots,B_m\subset[0,1]$ of positive measure with $\sup B_i\leq\inf B_{i+1}$ and a sign $\varepsilon\in\{\pm1\}$ such that $(-1)^i \varepsilon h>0$ on $B_i$ for all $i = 0,\dots,m$. If $h=0$ a.e., we set $S(h)=0$.
\end{definition}

It follows directly from the definition that $S(-h)=S(h)$ and that $S(h)=0$ if $h\geq0$ a.e. or $h\leq0$ a.e.

\begin{lemma}\label{lem:sub}
If $\sgn h_1=\sgn h_2$ a.e. on the set $\left\{h_1 \neq 0\right\}$, then $S(h_1)\leq S(h_2)$. Moreover, if $\sgn h_1=\sgn h_2$ a.e., then $S(h_1)=S(h_2)$.
\end{lemma}
\begin{proof}
Let $\Omega$ be a set of measure zero outside which either $h_1=0$ or $\sgn h_1=\sgn h_2$. If $B_0,\dots,B_m$ and $\varepsilon$ are taken from Definition \ref{def:S} for the function $h_1$, then the sets $B_i\setminus\Omega$ are ordered, have positive measure and $(-1)^i\varepsilon h_2>0$ on them, hence $S(h_2)\geq m$ and, taking the supremum over $m$, $S(h_2)\geq S(h_1)$. The second statement of the lemma is obtained by applying the first one in both directions.
\end{proof}

\begin{lemma}\label{lem:step}
\begin{enumerate}
\item[\textup{(a)}] If $\sigma\in\Sigma$ has $m$ sign changes, then $S(\sigma)=m$.
\item[\textup{(b)}] If $g\in C[0,1]$, $g\not\equiv0$ and the set of zeros of the function $g$ is finite, then $\sgn g$ coincides a.e. with some function $\sigma\in\Sigma$, and $S(g)=S(\sigma)$.
\end{enumerate}
\end{lemma}

\begin{proof}
(a) The intervals of constancy of the function $\sigma$ give $m+1$ ordered sets of positive measure with alternating signs, hence $S(\sigma)\geq m$. Conversely, choosing a point in each of the sets $B_0,\dots,B_l$ from Definition \ref{def:S}, we obtain $l+1$ points at which the signs of $\sigma$ alternate, so that $\sigma$ changes sign at least $l$ times, hence $S(\sigma)\leq m$.

(b) Between adjacent zeros the sign of the continuous function $g$ is constant, that is, $\sgn g$ coincides a.e. with some function $\sigma\in\Sigma$, and $S(g)=S(\sigma)$ by Lemma \ref{lem:sub}.
\end{proof}

\begin{lemma}\label{lem:rolle}
Let $h$ be absolutely continuous on $[0,1]$, $h\not\equiv0$, and let $\nu\in\{0,1,2\}$ be the number of endpoints of the interval at which $h$ vanishes. Then
$$
  S(h') \geq S(h)+\nu-1 .
$$
\end{lemma}

\begin{proof}
First let $S(h)=m<\infty$. For $m=0$ take any point $t_0\in(0,1)$ with $h(t_0)\neq 0$ and define $\varepsilon:=\sgn h(t_0)$. For $m >0$ choose ordered sets $B_0,\dots,B_m$ of positive measure and a sign $\varepsilon \in \{\pm 1\}$ with $(-1)^i \varepsilon h>0$ on $B_i$. Since $|B_i|>0$ and the sets are ordered, there exist points $t_i\in B_i\cap(0,1)$, $t_0<t_1<\dots<t_m$. If $h(0)=0$, we add the point $0$ to the list on the left, and if $h(1)=0$, we add the point $1$ on the right, and obtain $m+\nu+1$ points $\tau_0<\tau_1<\dots<\tau_{m+\nu}$.

The differences $h(\tau_{j+1})-h(\tau_j)=\int_{\tau_j}^{\tau_{j+1}}h'(t)\,dt$, $j=0,\dots,m+\nu-1$, strictly alternate in sign: $h(t_{i+1})-h(t_i)$ has the sign $(-1)^{i+1}\varepsilon$, the difference $h(t_0)-h(0)=h(t_0)$ has the sign $\varepsilon$, and the difference $h(1)-h(t_m)=-h(t_m)$ has the sign $(-1)^{m+1}\varepsilon$. If $\int_{\tau_j}^{\tau_{j+1}}h'(t)\,dt$ has the sign $\eta_j$, then $\eta_jh'>0$ on a subset of the interval $(\tau_j,\tau_{j+1})$ of positive measure, since otherwise $\eta_jh'\leq0$ a.e. on this interval and the integral could not have the sign $\eta_j$. We obtain $m+\nu$ ordered sets of positive measure with strictly alternating signs of $h'$, that is, $S(h')\geq m+\nu-1$. If $S(h)=\infty$, then the same argument with arbitrarily large $m$ shows that $S(h')=\infty$.
\end{proof}

\begin{corollary}\label{cor:chain}
Let $m\geq1$.
\begin{enumerate}
\item[\textup{(a)}] If $h \in \mathring W_1^{m}[0,1]$, $h\not\equiv0$, then $S(h^{(m)})\geq S(h)+m$.
\item[\textup{(b)}] If $h \in W_1^{m}[0,1]$, $h\not\equiv0$ and $h$ vanishes at no fewer than $\nu \in\{0,1,2\}$ endpoints of the interval, then $S(h) \leq S(h^{(m)})+m-\nu$.
\end{enumerate}
\end{corollary}
\begin{proof}
(a) None of the functions $h,h',\dots,h^{(m)}$ vanishes identically, since otherwise $h$ is a polynomial of degree less than $m$ with zero values $h^{(j)}(0)$ for all $j=0,\dots,m-1$, that is, $h\equiv0$. Each of the functions $h,h',\dots,h^{(m-1)}$ vanishes at both endpoints of the interval, hence $m$ applications of Lemma \ref{lem:rolle} with $\nu=2$ give the claim.

(b) The first application of Lemma \ref{lem:rolle} gives $S(h')\geq S(h)+\nu-1$, and each subsequent one gives $S(h^{(j+1)})\geq S(h^{(j)})-1$, as long as $h^{(j)}\not\equiv0$. Thus $S(h^{(j)})\geq S(h)+\nu-j$ for all $j\geq1$ with $h^{(j-1)}\not\equiv0$. If $h^{(j)}\not\equiv0$ for all $j\leq m-1$, then we obtain the claim for $j=m$. Let $1\leq j\leq m-1$ be the smallest order for which $h^{(j)}\equiv0$. Then $h^{(j-1)}$ is a nonzero constant, $S(h^{(j-1)})=0$, and by the above $S(h)\leq j-1-\nu\leq m-\nu$ (for $j=1$ the function $h$ itself is a nonzero constant, so that $\nu=0$ and $S(h)=0$). Since $S(h^{(m)})=0$, the inequality $S(h)\leq S(h^{(m)})+m-\nu$ holds.
\end{proof}

\begin{lemma}\label{lem:spline}
Let $a\in(0,1)$ and $h(x) = c(a-x)_+^{n-1}+u(x)$, where $c \in \R$, $u \in \mathcal{P}_{n-1}$ and $h \not\equiv0$ on each of the intervals $[0,a]$ and $[a,1]$. Then $S(h)\leq n$ and $h\neq 0$ a.e.
\end{lemma}

\begin{proof}
The function $h$ belongs to $W_1^{n-1}[0,1]$, and $h^{(n-1)}$ coincides a.e. with a step function with the single jump point $a$, therefore $S(h^{(n-1)})\leq 1$ and, by Corollary \ref{cor:chain}(b) with $m=n-1$ and $\nu=0$, $S(h)\leq n$. Since on each of the intervals $[0,a]$ and $[a,1]$ the function $h$ coincides with a nonzero polynomial, we have $h\neq 0$ a.e.
\end{proof}

\begin{lemma}\label{lem:zeros}
Let $g\in\mathring W^{n-1}_1[0,1]$ be a function that does not vanish identically on any interval, let $z_1<\dots<z_l$ be some zeros of the function $g$ on $(0,1)$, $l\geq1$, and let $z_0:=0$, $z_{l+1}:=1$. Let also $t_i\in(z_i,z_{i+1})$ be points at which $g(t_i)\neq0$, $i=0,\dots,l$, and let the number of sign changes in the sequence $g(t_0),g(t_1),\dots,g(t_l)$ be equal to $s$. Then
$$
S(g')\geq2l+1-s,\qquad S(g^{(n-1)})\geq n+2l-1-s.
$$
In particular, $S(g^{(n-1)})\geq n+1$ if $l\geq2$ or if $l=1$ and $g(t_0)g(t_1)>0$.
\end{lemma}

\begin{proof}
Define $\varepsilon_i:=\sgn g(t_i)$. Since
$$
\int_{z_i}^{t_i}g'(x)\,dx=g(t_i),\qquad \int_{t_i}^{z_{i+1}}g'(x)\,dx=-g(t_i),
$$
the function $g'$ takes the sign $\varepsilon_i$ on a subset of the interval $(z_i,t_i)$ of positive measure and the sign $-\varepsilon_i$ on a subset of the interval $(t_i,z_{i+1})$ of positive measure. The resulting $2l+2$ sets are ordered, and the signs of $g'$ on them form the sequence $\varepsilon_0,-\varepsilon_0,\varepsilon_1,-\varepsilon_1,\dots,\varepsilon_l,-\varepsilon_l$, in which sign changes occur inside each of the $l+1$ pairs and, in addition, between $-\varepsilon_i$ and $\varepsilon_{i+1}$ when $\varepsilon_{i+1}=\varepsilon_i$, that is, exactly $l-s$ times. Choosing from these sets a subsequence with strictly alternating signs, we obtain the first of the required inequalities. For $n=2$ the second inequality coincides with the first one, and for $n\geq3$ the function $g'$ belongs to $\mathring W^{n-2}_1[0,1]$ and $g'\not\equiv0$, therefore by Corollary \ref{cor:chain}(a) with $m=n-2$
$$
S(g^{(n-1)})\geq S(g')+n-2\geq n+2l-1-s.
$$
Finally, $s\leq l$, so that for $l\geq2$ we have $n+2l-1-s\geq n+l-1\geq n+1$, and for $l=1$ and $g(t_0)g(t_1)>0$ we have $s=0$ and $n+2l-1-s=n+1$.
\end{proof}

\section{Solutions of the canonical system}\label{sec:euler}

Recall that by Lemma \ref{VLamrep}
\begin{equation}\label{eq:Lsup}
\Lambda = \sup_{g\in\mathcal V}\|g\|_1,
\end{equation}
where $\mathcal V=\{g\in V:\ \|g^{(n-1)}\|_p\leq1\}$. Since the embedding of $\mathring W^{n-1}_p[0,1]$ into $L_1[0,1]$ is compact, the supremum in problem \eqref{eq:Lsup} is attained. Throughout what follows $\hat g$ denotes an extremal of problem \eqref{eq:Lsup} with $\|\hat g^{(n-1)}\|_p=1$.

\begin{theorem}\label{thm:euler}
Let $\hat g$ be an extremal of problem \eqref{eq:Lsup} such that $\|\hat g^{(n-1)}\|_p=1$ and let $\hat y:=(\hat g^{(n-1)})_{(p)}$. Then $\hat y\in W^{n-1}_{\infty}[0,1]$, the set $\{\hat g=0\}$ has measure zero, and for $\lambda:=\Lambda^{-1}$ there exists $\beta\in\R$ such that
$$
\hat g^{(n-1)}=(\hat y)_{(p')},\qquad
\hat y^{(n-1)}=(-1)^{n-1}\bigl[\lambda\,\sgn\hat g+\beta\bigr]\ \text{ a.e.}
$$
\end{theorem}
\begin{proof}
Define $\omega:=\sgn\hat g$, so that $|\omega|\leq1$ and, by the definition of $\Lambda$,
$$
\int_0^1\omega(x)\hat g(x)\,dx=\|\hat g\|_1=\Lambda,\qquad \int_0^1\omega(x)g(x)\,dx\leq\|g\|_1\leq\Lambda,\quad g\in\mathcal V.
$$
Therefore, by Lemma \ref{lem:dual} applied to the function $\omega$ and the space $\mathcal P_{n-1}$,
$$
\Lambda=\sup_{g\in\mathcal V}\int_0^1\omega(x)g(x)\,dx=\|E(\varphi)\|_{p'},\qquad \varphi(x):=\int_x^1\frac{(t-x)^{n-2}}{(n-2)!}\,\omega(t)\,dt,
$$
where $E(\varphi)=\varphi-\hat u$ is the error of best approximation to the function $\varphi$ in the space $\mathcal P_{n-1}$, and the supremum is attained only at the function $g\in\mathcal V$ with $g^{(n-1)}=\bigl(E(\varphi)/\Lambda\bigr)_{(p')}$. Since it is attained at $\hat g$, we have $\hat g^{(n-1)}=\bigl(E(\varphi)/\Lambda\bigr)_{(p')}$, that is, $\hat y=E(\varphi)/\Lambda$. The function $\varphi$ belongs to $W^{n-1}_\infty[0,1]$ and $\varphi^{(n-1)}=(-1)^{n-1}\omega$ a.e., while $\hat u^{(n-1)}$ is a constant, therefore $\hat y\in W^{n-1}_\infty[0,1]$ and
$$
(-1)^{n-1}\hat y^{(n-1)}=\lambda\omega+\beta\ \text{ a.e.},\qquad \beta:=(-1)^n\lambda\,\hat u^{(n-1)},
$$
that is, the second of the required equalities holds, and the first one is the definition of $\hat y$.

Define $Z:=\{\hat g=0\}$ and let us show that $|Z|=0$. The function $\tilde\omega:=\omega+\chi_Z$ also satisfies the conditions $|\tilde\omega|\leq1$ and $\int_0^1\tilde\omega\hat g\,dx=\Lambda$, since $\hat g=0$ on $Z$, therefore by the above $\hat g^{(n-1)}=\bigl(E(\tilde\varphi)/\Lambda\bigr)_{(p')}$, where $\tilde\varphi$ is constructed from $\tilde\omega$ in the same way as $\varphi$ from $\omega$. Since the map $x\mapsto(x)_{(p')}$ is one-to-one, we have $E(\tilde\varphi)=E(\varphi)$ and, consequently, $\tilde\varphi-\varphi\in\mathcal P_{n-1}$, and its derivative of order $n-1$, which is equal to $(-1)^{n-1}\chi_Z$ a.e., is constant. Thus either $|Z|=0$ or $|Z|=1$, and the second equality cannot hold, since $\hat g\not\equiv0$.
\end{proof}

The system
\begin{equation}\label{eq:can-i}
g^{(n-1)}=(y)_{(p')},
\end{equation}
\begin{equation}\label{eq:can-ii}
y^{(n-1)}=(-1)^{n-1}\bigl[\lambda\,\sgn g+\beta\bigr]\ \text{ a.e.}
\end{equation}
will be called the \emph{canonical system}, and a \emph{solution} of this system is a quadruple $(g,y,\lambda,\beta)$ such that $g\in W_p^{n-1}[0,1]$, $y\in W^{n-1}_{\infty}[0,1]$, the set $\{g=0\}$ has measure zero, $\lambda>0$, $\beta\in\R$ and equalities \eqref{eq:can-i}--\eqref{eq:can-ii} hold. Neither the boundary conditions, nor the condition $\int_0^1g(x)\,dx=0$, nor the normalization $\|y\|_{p'}=1$ is assumed in the definition of a solution. Note that by equality \eqref{eq:can-i} we have $|g^{(n-1)}|^p=|y|^{p'}$, so that
\begin{equation}\label{eq:norms}
\|g^{(n-1)}\|_p^p=\|y\|_{p'}^{p'}
\end{equation}
for any solution of the canonical system.

\begin{lemma}\label{prop:pins}
Let $(g,y,\lambda,\beta)$ be a solution of the canonical system. Then the function
\begin{equation}\label{eq:E}
  \mathcal E(x):=\frac{|y(x)|^{p'}}{p'}
  +\sum_{j=1}^{n-2}(-1)^{j}y^{(j)}(x)\,g^{(n-1-j)}(x)
  +\lambda|g(x)|+\beta g(x)
\end{equation}
is constant on $[0,1]$. If, in addition, $g\in \mathring W_p^{n-1}[0,1]$, then
\begin{enumerate}
\item[\textup{(a)}] $\mathcal E\equiv \dfrac{|y(0)|^{p'}}{p'}=\dfrac{|y(1)|^{p'}}{p'}=\Bigl(n-1+\dfrac1{p'}\Bigr)\|y\|_{p'}^{p'}$, hence
$$
  |y(0)|=|y(1)|=\bigl((n-1)p'+1\bigr)^{1/p'}\,\|y\|_{p'}.
$$
\item[\textup{(b)}] The function $g^{(n-1)}$ is continuous on $[0,1]$, and the function $g$ has no zeros in some punctured neighborhoods of the points $0$ and $1$, with $\sgn g=\sgn y(0)$ near the point $0$ and $\sgn g=(-1)^{n-1}\sgn y(1)$ near the point $1$.
\item[\textup{(c)}] $S(g)+n-1\leq S(g^{(n-1)})=S(y)\leq S(y^{(n-1)})+n-1$.
\item[\textup{(d)}] The function $g$ has finitely many zeros on the interval $[0,1]$, and $S(g)<\infty$.
\end{enumerate}
\end{lemma}

\begin{proof}
1. Let us show that $\mathcal E$ is constant. For $n=2$ the sum in formula \eqref{eq:E} is taken to be empty. Since all the terms are absolutely continuous, we have a.e.
$$
\left(\dfrac{|y|^{p'}}{p'}\right)'=(y)_{(p')}\,y'=g^{(n-1)}\,y',\quad (|g|)'=g' \,\sgn g ,
$$
and the derivative of the sum is equal to
\begin{multline*}
  \sum_{j=1}^{n-2}(-1)^j\bigl[y^{(j+1)}g^{(n-1-j)}+y^{(j)}g^{(n-j)}\bigr] \\
  =\sum_{j=1}^{n-2}(-1)^jy^{(j+1)}g^{(n-1-j)}-\sum_{j=0}^{n-3}(-1)^{j}y^{(j+1)}g^{(n-1-j)} =(-1)^{n-2}y^{(n-1)}g'-y'g^{(n-1)}.
\end{multline*}
Thus
\begin{multline*}
    \mathcal E'=g^{(n-1)}y'+(-1)^{n-2}y^{(n-1)}g'-y'g^{(n-1)}+(\lambda \sgn g+\beta)g'  \\
    =g'\bigl[(-1)^{n-2}y^{(n-1)}+\lambda \sgn g+\beta\bigr]=0\ \text{ a.e.},
\end{multline*}
where the last equality follows from equality \eqref{eq:can-ii}, and since $\mathcal E$ is absolutely continuous, it is constant.

2. (a) At the points $0$ and $1$ all the terms in formula \eqref{eq:E} containing $g$ or
$g^{(n-1-j)}$, $1\leq j\leq n-2$, vanish, hence, together with step 1, the first two equalities follow. To prove the third one we integrate $\mathcal E$ over $[0,1]$. We have
$$
\int_0^1\dfrac{|y(x)|^{p'}}{p'}dx = \dfrac{\|y\|_{p'}^{p'}}{p'},
$$
and, integrating by parts using the boundary conditions, for $j=1,\dots,n-2$ we obtain
$$
(-1)^j\int_0^1y^{(j)}(x)\,g^{(n-1-j)}(x)dx = \int_0^1 y(x)\,g^{(n-1)}(x)dx = \int_0^1 y(x)\,(y)_{(p')}(x)dx=\|y\|_{p'}^{p'},
$$
\begin{multline*}
\int_0^1(\lambda|g(x)|+\beta g(x))dx=\int_0^1(\lambda \sgn g(x)+\beta)g(x) dx\\
=(-1)^{n-1}\int_0^1 y^{(n-1)}(x)g(x) dx=\int_0^1  y(x)\,g^{(n-1)}(x)dx =\|y\|_{p'}^{p'}.
\end{multline*}
Summing all the terms, we have
$$
\int_0^1 \mathcal E(x)dx= \dfrac{\|y\|_{p'}^{p'}}{p'} + \sum_{j=1}^{n-2}\|y\|_{p'}^{p'} + \|y\|_{p'}^{p'} = \Bigl(n-1+\dfrac1{p'}\Bigr)\|y\|_{p'}^{p'},
$$
and since $\mathcal{E}$ is constant, the claim follows.

(b) The function $g^{(n-1)}=(y)_{(p')}$ is continuous on $[0,1]$, since $y \in W_{\infty}^{n-1}[0,1]$ and the map $x\mapsto (x)_{(p')}$ is continuous. The function $y$ does not vanish identically, since otherwise $g^{(n-1)}\equiv0$ and $g\in\mathcal P_{n-2}\cap\mathring W^{n-1}_p[0,1]$, that is, $g\equiv0$, which contradicts $|\{g=0\}|=0$. Therefore, by item (a), $y(0)\neq0$ and $y(1)\neq0$. By equality \eqref{eq:can-i} $\sgn g^{(n-1)}=\sgn y$, and by continuity there exists $\delta\in(0,1)$ such that $\sgn g^{(n-1)}(t)=\sgn y(0)\neq0$ for all $t\in[0,\delta]$. Since $g\in \mathring W_p^{n-1}[0,1]$, we have
$$
g(x)=\int_0^x \frac{(x-t)^{n-2}}{(n-2)!}\, g^{(n-1)}(t)\,dt, \qquad x\in[0,1],
$$
and for $x\in(0,\delta]$ the integrand is nonzero on $[0,x)$ and has the sign $\sgn y(0)$, hence $g(x)\neq 0$ and $\sgn g(x)=\sgn y(0)$. In the same way, there exists $\delta\in(0,1)$ for which $\sgn g^{(n-1)}(t)=\sgn y(1)\neq0$ for all $t\in[1-\delta,1]$, and from the representation
$$
g(x)=\int_1^x \frac{(x-t)^{n-2}}{(n-2)!}\, g^{(n-1)}(t)\,dt=(-1)^{n-1}\int_x^1 \frac{(t-x)^{n-2}}{(n-2)!}\, g^{(n-1)}(t)\,dt
$$
we obtain that $g(x)\neq 0$ and $\sgn g(x)=(-1)^{n-1}\sgn y(1)$ for $x\in[1-\delta,1)$.

(c) Since $g\in\mathring W_1^{n-1}[0,1]$, $g\not\equiv0$ and by equality \eqref{eq:can-i} $\sgn g^{(n-1)}=\sgn y$, by Corollary \ref{cor:chain}(a) and Lemma \ref{lem:sub}
$$
S(g)+n-1\leq S(g^{(n-1)})=S(y).
$$
Moreover, since $y\in W_1^{n-1}[0,1]$ and $y\not\equiv0$ by item (b), by Corollary \ref{cor:chain}(b) with $\nu=0$
$$
S(y)\leq S(y^{(n-1)})+n-1.
$$

(d) Suppose that the set of zeros of the function $g$ is infinite. Then it has a limit point $\tau\in[0,1]$, and by item (b) $\tau\in(0,1)$. By Rolle's theorem, between two zeros of the function $g^{(j)}$ there is a zero of the function $g^{(j+1)}$, therefore the zeros of each of the functions $g^{(j)}$, $j=0,\dots,n-1$, accumulate at the point $\tau$, and by continuity $g^{(j)}(\tau)=0$ for all $j=0,\dots,n-1$. In particular, by equality \eqref{eq:can-i}, $y(\tau)=0$. Then all the terms in formula \eqref{eq:E} vanish at the point $\tau$, that is, $\mathcal E(\tau)=0$, which contradicts item (a), since $y\not\equiv0$. Thus the set of zeros of the function $g$ is finite, and $S(g)<\infty$ by Lemma \ref{lem:step}(b).
\end{proof}

\begin{lemma}\label{lem:sym}
Let $(g,y,\lambda,\beta)$ be a solution of the canonical system. Then the quadruples
$$
(-g,\,-y,\,\lambda,\,-\beta)\qquad\text{and}\qquad \bigl(g(1-\,\cdot\,),\,(-1)^{n-1}y(1-\,\cdot\,),\,\lambda,\,\beta\bigr)
$$
are also solutions of the canonical system and $S(-g)=S(g(1-\,\cdot\,))=S(g)$. Moreover, each of the conditions $g\in\mathring W^{n-1}_p[0,1]$, $g\in V$ and $\|y\|_{p'}=1$ is preserved under both transformations.
\end{lemma}

\begin{proof}
Equalities \eqref{eq:can-i}--\eqref{eq:can-ii} for the first quadruple are verified directly, since the map $x\mapsto(x)_{(p')}$ is odd, and for the second one by the change of variable $x\mapsto1-x$, under which $g^{(n-1)}$ and $y^{(n-1)}$ are multiplied by $(-1)^{n-1}$. The preservation of the measure of the zero set, of the norms, of the boundary conditions and of the condition $\int_0^1g(x)\,dx=0$ is verified in the same way. The equality $S(-g)=S(g)$ follows from Definition \ref{def:S}, and the reflection $x\mapsto1-x$ takes ordered sets of positive measure to sets ordered in the reverse order, therefore $S(g(1-\,\cdot\,))=S(g)$.
\end{proof}

\begin{lemma}\label{lem:pair}
Let $(g,y,\lambda,\beta)$ be a solution of the canonical system such that $g\in V$ and $\|g^{(n-1)}\|_p=1$. Then $\|y\|_{p'}=1$, $S(g)\geq1$ and $|\beta|<\lambda$.
\end{lemma}

\begin{proof}
The equality $\|y\|_{p'}=1$ follows from relation \eqref{eq:norms}. The conditions $\int_0^1 g(x)\,dx=0$ and $g\not\equiv 0$ imply that the function $g$ takes values of both signs on sets of positive measure, hence $S(g)\geq 1$ and, by Lemma \ref{prop:pins}(c), $S(y^{(n-1)})\geq S(g)\geq1$. Suppose that $|\beta|\geq\lambda$. Then a.e. on $[0,1]$ the function $\lambda\sgn g+\beta$ is nonnegative if $\beta\geq\lambda$ and nonpositive if $\beta\leq-\lambda$, and by equality \eqref{eq:can-ii} the same is true, up to sign, for the function $y^{(n-1)}$, so that $S(y^{(n-1)})=0$. This contradiction shows that $|\beta|<\lambda$.
\end{proof}

\begin{definition}\label{def:normal}
A normalized solution of the canonical system is a solution $(g,y,\lambda,\beta)$ for which $g\in\mathring W^{n-1}_p[0,1]$, $\|y\|_{p'}=1$, $|\beta|<\lambda$ and $g>0$ in some punctured neighborhood of the point $0$. The number $N:=S(g)$, which is finite by Lemma \ref{prop:pins}(d), is called the level of the normalized solution, the numbers
$$
\ell^+:=\lambda+\beta>0,\qquad \ell^-:=\lambda-\beta>0
$$
are called its indices, and the number $c:=1-\beta/\lambda\in(0,2)$ is called the parameter of the normalized solution. A normalized solution for which $g\in V$ is called a spectral solution.
\end{definition}

The indices and the parameter of a normalized solution satisfy the relations
\begin{equation}\label{eq:indices}
\ell^+=(2-c)\lambda,\qquad \ell^-=c\lambda,\qquad \frac{\ell^-}{\ell^+}=\frac{c}{2-c},
\end{equation}
which are verified directly, and equality \eqref{eq:can-ii} for a normalized solution can be written in the form
\begin{equation}\label{eq:can2}
(-1)^{n-1}y^{(n-1)}=\ell^+\ \text{ a.e. on }\{g>0\},\qquad (-1)^{n-1}y^{(n-1)}=-\ell^-\ \text{ a.e. on }\{g<0\}.
\end{equation}

\begin{corollary}\label{cor:pair}
Let $(g,y,\lambda,\beta)$ be a solution of the canonical system such that $g\in V$ and $\|g^{(n-1)}\|_p=1$. Then one of the quadruples $(g,y,\lambda,\beta)$, $(-g,-y,\lambda,-\beta)$ is a spectral solution of level $S(g)$. In particular, one of the functions $\pm\hat g$ is the first component of a spectral solution with $\lambda=\Lambda^{-1}$.
\end{corollary}

\begin{proof}
By Lemma \ref{prop:pins}(b) the function $g$ has constant sign in some punctured neighborhood of the point $0$. If $g>0$ near the point $0$, then by Lemma \ref{lem:pair} the quadruple $(g,y,\lambda,\beta)$ is a spectral solution. Otherwise, by Lemmas \ref{lem:sym} and \ref{lem:pair}, the quadruple $(-g,-y,\lambda,-\beta)$ is a solution of the canonical system with $-g\in V$, $\|-y\|_{p'}=1$, $|-\beta|<\lambda$, $-g>0$ near the point $0$ and $S(-g)=S(g)$, that is, a spectral solution of level $S(g)$. The last statement follows from Theorem \ref{thm:euler}.
\end{proof}

\begin{lemma}\label{prop:normal}
Let $(g,y,\lambda,\beta)$ be a normalized solution of level $N$. Then
\begin{enumerate}
\item[\textup{(a)}] The function $g$ has exactly $N$ zeros $a_1<\dots<a_N$ on $(0,1)$, and $(-1)^jg>0$ on $(a_j,a_{j+1})$ for all $j=0,\dots,N$, where $a_0:=0$, $a_{N+1}:=1$.
\item[\textup{(b)}] $y(0)=\bigl((n-1)p'+1\bigr)^{1/p'}$ and $y(1)=(-1)^{N+n-1}\bigl((n-1)p'+1\bigr)^{1/p'}$.
\end{enumerate}
\end{lemma}

\begin{proof}
(a) Since $|\beta|<\lambda$, on the set $\{g\neq0\}$, that is, a.e., we have $\sgn(\lambda\sgn g+\beta)=\sgn g$, and by equality \eqref{eq:can-ii} $\sgn y^{(n-1)}=(-1)^{n-1}\sgn g$ a.e., hence $S(y^{(n-1)})=S(g)=N$ by Lemma \ref{lem:sub} and $S(g^{(n-1)})\leq N+n-1$ by Lemma \ref{prop:pins}(c). By Lemma \ref{prop:pins}(b) the function $g^{(n-1)}$ is continuous, so that $g\in C^{n-1}[0,1]$, and since the set $\{g=0\}$ has measure zero, the function $g$ does not vanish identically on any interval. If $z_1<\dots<z_l$ are zeros of the function $g$ on $(0,1)$, then Lemma \ref{lem:zeros} gives $S(g^{(n-1)})\geq n+l-1$, and hence $l\leq N$. Thus the set of zeros of the function $g$ is finite, and by Lemma \ref{lem:step} $\sgn g$ coincides a.e. with a function $\sigma\in\Sigma$ having exactly $S(g)=N$ sign changes. Since $g$ is continuous, each jump point of the function $\sigma$ is a zero of the function $g$, so that $l\geq N$. Consequently, $l=N$, the function $g$ changes sign at each of its zeros $a_1<\dots<a_N$ and keeps its sign on each of the intervals $(a_j,a_{j+1})$, and since $g>0$ near the point $0$, we have $(-1)^jg>0$ on $(a_j,a_{j+1})$.

(b) By Lemma \ref{prop:pins}(a) and the condition $\|y\|_{p'}=1$
$$
|y(0)|=|y(1)|=\bigl((n-1)p'+1\bigr)^{1/p'},
$$
and by Lemma \ref{prop:pins}(b) the sign of $g$ near the point $0$ is equal to $\sgn y(0)$ and near the point $1$ it is equal to $(-1)^{n-1}\sgn y(1)$. Since $g>0$ near the point $0$, we have $y(0)>0$, and by item (a) $(-1)^N=(-1)^{n-1}\sgn y(1)$, hence $\sgn y(1)=(-1)^{N+n-1}$.
\end{proof}

The zeros of a spectral solution of level $N$ form a configuration of $N$ knots, and the function $y$ coincides, up to the factor $\lambda$, with the error of best approximation to the function $2R_{\mathfrak a}$ corresponding to this configuration. This is what relates the canonical system to the knot form of the problem.

\begin{lemma}\label{lem:knots}
Let $(g,y,\lambda,\beta)$ be a spectral solution of level $N\geq1$. Then the function $g$ has exactly $N$ zeros $a_1<\dots<a_N$ on $(0,1)$, and for the knot configuration $\mathfrak a:=(a_1,\dots,a_N)$ we have $y=\lambda(2R_{\mathfrak a}-\hat u_{\mathfrak a})$, where $\hat u_{\mathfrak a}$ is the element of best approximation to the function $2R_{\mathfrak a}$ in the space $\mathcal P_{n-1}$, and
$$
\inf_{u\in\mathcal P_{n-1}}\|2R_{\mathfrak a}-u\|_{p'}=\frac1\lambda.
$$
\end{lemma}

\begin{proof}
By Lemma \ref{prop:normal}(a) the function $g$ has exactly $N$ zeros $a_1<\dots<a_N$, and $\sgn g$ coincides a.e. with the function $\sigma\in\Sigma$ that has jump points $a_1<\dots<a_N$ and is equal to $1$ on $(0,a_1)$, therefore equality \eqref{eq:can-ii} takes the form $(-1)^{n-1}y^{(n-1)}=\lambda\sigma+\beta$ a.e. By formula \eqref{eq:phisigma} with $\varepsilon=1$ the function $(-1)^NS_1+2R_{\mathfrak a}$ has derivative of order $n-1$ equal to $(-1)^{n-1}\sigma$ a.e., while $S_1\in\mathcal P_{n-1}$ and $(-1)^{n-1}S_1^{(n-1)}=1$. Consequently, the function $y$ differs from $2\lambda R_{\mathfrak a}$ by a polynomial in $\mathcal P_{n-1}$ and has the form $y=\lambda(2R_{\mathfrak a}-v)$ with some $v\in\mathcal P_{n-1}$. Since $g\in V$, by Lemma \ref{lem:jets} we have $(y)_{(p')}=g^{(n-1)}\perp\mathcal P_{n-1}$, and hence also $(2R_{\mathfrak a}-v)_{(p')}\perp\mathcal P_{n-1}$, and by the criterion of best approximation $v=\hat u_{\mathfrak a}$. Finally, $1=\|y\|_{p'}=\lambda\|2R_{\mathfrak a}-\hat u_{\mathfrak a}\|_{p'}$, which gives the required equality.
\end{proof}

\section{Zero-level and first-level solutions}\label{sec:family}

For $a\in[0,1]$ and $c\in\R$ define
$$
F(a,c):=\inf_{u\in\mathcal P_{n-2}}\|2S_a-cS_1-u\|_{p'}.
$$
We denote by $E(S_1)=S_1-\hat v$ the error of best approximation to the polynomial $S_1$ in the space $\mathcal P_{n-2}$, so that $\|E(S_1)\|_{p'}=\inf\limits_{u\in\mathcal P_{n-2}}\|S_1-u\|_{p'}$. For $c\in(0,2)$ we have $F(a,c)>0$ for all $a\in[0,1]$, since for $a\in(0,1)$ the function $2S_a-cS_1$ is not a polynomial, and for $a\in\{0,1\}$ these are the functions $-cS_1$ and $(2-c)S_1$, respectively, which do not lie in $\mathcal P_{n-2}$. For $a\in[0,1]$ and $c\in(0,2)$ denote by $\hat u_{a,c}$ the element of best approximation to the function $2S_a-cS_1$ in the space $\mathcal P_{n-2}$ and define $y_{a,c}:=2S_a-cS_1-\hat u_{a,c}$, so that $F(a,c)=\|y_{a,c}\|_{p'}$, and
$$
g_{a,c}(x):=\frac{1}{F(a,c)^{p'-1}}\int_0^x\frac{(x-t)^{n-2}}{(n-2)!}\,(y_{a,c}(t))_{(p')}\,dt.
$$

\begin{lemma}\label{lem:Fdual}
\begin{enumerate}
\item[\textup{(a)}] For any $c\in(0,2)$ the following equalities hold:
$$
y_{0,c}=-c\,E(S_1),\qquad y_{1,c}=(2-c)\,E(S_1),
$$
$$
F(0,c)=c\,\|E(S_1)\|_{p'},\qquad F(1,c)=(2-c)\,\|E(S_1)\|_{p'}.
$$
\item[\textup{(b)}] For any $a\in[0,1]$ and $c\in(0,2)$ we have
$$
F(a,c)=\sup_{g\in\mathcal W}\int_0^1\bigl(2\chi_{[0,a]}(x)-c\bigr)g(x)\,dx,
$$
and the supremum is attained at the function $g_{a,c}\in\mathcal W$ with $\|g_{a,c}^{(n-1)}\|_p=1$.
\end{enumerate}
\end{lemma}

\begin{proof}
(a) For $a\in\{0,1\}$ we have $2S_0-cS_1=-cS_1$ and $2S_1-cS_1=(2-c)S_1$, and by the uniqueness of the element of best approximation $\hat u_{0,c}=-c\hat v$ and $\hat u_{1,c}=(2-c)\hat v$, which gives the required equalities.

(b) By formula \eqref{eq:JS}
$$
\int_x^1\frac{(t-x)^{n-2}}{(n-2)!}\,\bigl(2\chi_{[0,a]}(t)-c\bigr)\,dt=2S_a(x)-cS_1(x),
$$
therefore the claim follows from Lemma \ref{lem:dual} applied to the function $\omega=2\chi_{[0,a]}-c$ and the space $\mathcal P_{n-2}$.
\end{proof}

\begin{lemma}\label{lem:mirror}
For any $a\in[0,1]$ and $c\in(0,2)$ we have $F(1-a,2-c)=F(a,c)$.
\end{lemma}

\begin{proof}
For any $x\in\R$ we have $(x)_+^{n-1}=x^{n-1}-(-1)^{n-1}(-x)_+^{n-1}$, therefore
$$
S_a(1-x)=\frac{(x-(1-a))_+^{n-1}}{(n-1)!}=\frac{(x-(1-a))^{n-1}}{(n-1)!}-(-1)^{n-1}S_{1-a}(x).
$$
The polynomials $(x-(1-a))^{n-1}$, $x^{n-1}$ and $(-1)^{n-1}(1-x)^{n-1}$ have the same leading coefficient and, consequently, differ from one another by elements of $\mathcal P_{n-2}$. Therefore there exist $v_1,v_2\in\mathcal P_{n-2}$ for which
$$
(-1)^{n-1}S_a(1-x)=S_1(x)-S_{1-a}(x)+v_1(x),\qquad (-1)^{n-1}S_1(1-x)=S_1(x)+v_2(x),
$$
and, consequently, there exists $v\in\mathcal P_{n-2}$ such that
$$
(-1)^{n-1}\bigl(2S_a(1-x)-cS_1(1-x)\bigr)=-\bigl(2S_{1-a}(x)-(2-c)S_1(x)\bigr)+v(x),\qquad x\in[0,1].
$$
The map $h\mapsto(-1)^{n-1}h(1-\,\cdot\,)$ is an isometry of the space $L_{p'}[0,1]$ and takes $\mathcal P_{n-2}$ to itself, hence
\begin{multline*}
F(a,c)=\inf_{u\in\mathcal P_{n-2}}\bigl\|(-1)^{n-1}\bigl(2S_a-cS_1\bigr)(1-\,\cdot\,)-u\bigr\|_{p'}\\
=\inf_{u\in\mathcal P_{n-2}}\bigl\|2S_{1-a}-(2-c)S_1-u\bigr\|_{p'}=F(1-a,2-c).
\end{multline*}
\end{proof}

\begin{lemma}\label{lem:envelope}
\begin{enumerate}
\item[\textup{(a)}] The function $F$ is continuous on $[0,1]\times\R$, and the maps $(a,c)\mapsto y_{a,c}$ and $(a,c)\mapsto g_{a,c}$ are continuous on $[0,1]\times(0,2)$ with values in $C[0,1]$.
\item[\textup{(b)}] If $0\leq a<b\leq1$ and $c\in(0,2)$, then
$$
2\int_a^bg_{a,c}(x)\,dx\leq F(b,c)-F(a,c)\leq2\int_a^bg_{b,c}(x)\,dx.
$$
\end{enumerate}
\end{lemma}

\begin{proof}
(a) The map $(a,c)\mapsto2S_a-cS_1$ is continuous with values in $C[0,1]$ and, consequently, in $L_{p'}[0,1]$, and the distance to a subspace satisfies the Lipschitz condition with constant $1$ (see \cite[Ch.~I, Theorem 6.5]{Singer}), that is,
$$
|F(a,c)-F(b,d)|\leq\|(2S_a-cS_1)-(2S_b-dS_1)\|_{p'},
$$
which implies the continuity of $F$. The metric projection onto the finite-dimensional subspace $\mathcal P_{n-2}$ of the space $L_{p'}[0,1]$ is continuous (see \cite[Ch.~II, Theorem 5.4]{Singer}), and in the finite-dimensional space $\mathcal P_{n-2}$ convergence in $L_{p'}[0,1]$ is equivalent to uniform convergence, therefore the map $(a,c)\mapsto\hat u_{a,c}$, and with it the map $(a,c)\mapsto y_{a,c}$, is continuous with values in $C[0,1]$. Thus the function $(a,c,t)\mapsto(y_{a,c}(t))_{(p')}$ is continuous on $[0,1]\times(0,2)\times[0,1]$, and by the theorem on the continuity of an integral depending on parameters the function $(a,c,x)\mapsto g_{a,c}(x)$ is continuous on $[0,1]\times(0,2)\times[0,1]$, and since it is uniformly continuous on compact subsets, the map $(a,c)\mapsto g_{a,c}$ is continuous with values in $C[0,1]$.

(b) Since $g_{a,c}\in\mathcal W$, Lemma \ref{lem:Fdual}(b) with $b$ in place of $a$ gives
\begin{multline*}
F(b,c)\geq\int_0^1\bigl(2\chi_{[0,b]}(x)-c\bigr)g_{a,c}(x)\,dx\\
=\int_0^1\bigl(2\chi_{[0,a]}(x)-c\bigr)g_{a,c}(x)\,dx+2\int_a^bg_{a,c}(x)\,dx=F(a,c)+2\int_a^bg_{a,c}(x)\,dx.
\end{multline*}
Similarly, $F(a,c)\geq F(b,c)-2\int_a^bg_{b,c}(x)\,dx$.
\end{proof}

\begin{lemma}\label{lem:eY}
The polynomial $E(S_1)$ has degree exactly $n-1$, all its zeros are simple and lie in the interval $(0,1)$, and $E(S_1)(0)>0$.
\end{lemma}

\begin{proof}
The leading coefficient of the polynomial $E(S_1)=S_1-\hat v$ coincides with the leading coefficient of $S_1$ and is equal to $(-1)^{n-1}/(n-1)!$, therefore $(-1)^{n-1}(n-1)!\,E(S_1)$ is the polynomial of degree $n-1$ with leading coefficient $1$ deviating least from zero in $L_{p'}[0,1]$. It is known that all zeros of such a polynomial are simple and lie inside the interval (see, for example, \cite[\S\,16]{Nikolskii1974}). If $z_1<\dots<z_{n-1}$ are these zeros, then
$$
E(S_1)(0)=\frac{(-1)^{n-1}}{(n-1)!}\prod_{i=1}^{n-1}(-z_i)=\frac{1}{(n-1)!}\prod_{i=1}^{n-1}z_i>0.
$$
\end{proof}

Since the function $F$ is continuous, for each $c\in(0,2)$ the number
$$
M(c):=\min_{a\in[0,1]}F(a,c)
$$
is well defined.

\begin{lemma}\label{lem:interior}
Let $c\in(0,2)$. Then $M(c)>0$, the minimum of the function $F(\,\cdot\,,c)$ on $[0,1]$ is attained only at interior points of the interval, and $g_{\hat a,c}(\hat a)=0$ for any minimum point $\hat a$.
\end{lemma}

\begin{proof}
1. Let us show that $F(a,c)<F(0,c)$ for all sufficiently small $a>0$. By Lemma \ref{lem:Fdual}(a) $y_{0,c}=-cE(S_1)$, and by Lemma \ref{lem:eY} $E(S_1)(0)>0$, therefore there exists $\delta_1>0$ for which $y_{0,c}<0$ on $[0,\delta_1]$. By Lemma \ref{lem:envelope}(a) $y_{a,c}\to y_{0,c}$ uniformly on $[0,1]$ as $a\to0+0$, therefore there exists $\delta\in(0,\delta_1)$ such that $y_{a,c}<0$ on $[0,\delta_1]$ for all $a\in(0,\delta)$. Then for $a\in(0,\delta)$ and $x\in(0,a]$
$$
g_{a,c}(x)=\frac{1}{F(a,c)^{p'-1}}\int_0^x\frac{(x-t)^{n-2}}{(n-2)!}\,(y_{a,c}(t))_{(p')}\,dt<0,
$$
since the integrand is negative on $[0,x)$, and by Lemma \ref{lem:envelope}(b)
$$
F(a,c)-F(0,c)\leq2\int_0^ag_{a,c}(x)\,dx<0,\qquad a\in(0,\delta).
$$

Further, by Lemma \ref{lem:mirror}, $F(a,c)=F(1-a,2-c)$, where $2-c\in(0,2)$, therefore by the above, applied to the parameter $2-c$, for all values $a<1$ sufficiently close to $1$ we have $F(a,c)<F(1,c)$. Thus neither the point $a=0$ nor the point $a=1$ is a minimum point of the function $F(\,\cdot\,,c)$, that is, the minimum is attained only at interior points, and $M(c)>0$, since $F(a,c)>0$ for all $a\in[0,1]$.

2. Let $\hat a$ be a minimum point and $0<a<\hat a<b<1$. By Lemma \ref{lem:envelope}(b) and the minimality of $F(\hat a,c)$ we have
$$
2\int_a^{\hat a}g_{a,c}(x)\,dx\leq F(\hat a,c)-F(a,c)\leq0\leq F(b,c)-F(\hat a,c)\leq2\int_{\hat a}^bg_{b,c}(x)\,dx.
$$
By Lemma \ref{lem:envelope}(a) $g_{a,c}\to g_{\hat a,c}$ uniformly on $[0,1]$ as $a\to\hat a$, therefore the mean values of the function $g_{a,c}$ over the interval $[a,\hat a]$ and of the function $g_{b,c}$ over the interval $[\hat a,b]$ tend to $g_{\hat a,c}(\hat a)$ as $a\to\hat a-0$ and $b\to\hat a+0$. Dividing the left-hand inequality by $\hat a-a$ and the right-hand one by $b-\hat a$ and passing to the limit, we obtain $2g_{\hat a,c}(\hat a)\leq0\leq2g_{\hat a,c}(\hat a)$, that is, $g_{\hat a,c}(\hat a)=0$.
\end{proof}

\begin{lemma}\label{prop:Bc}
Let $c\in(0,2)$ and let $\hat a\in(0,1)$ be a minimum point of the function $F(\,\cdot\,,c)$. Define
$$
g_c:=g_{\hat a,c},\qquad y_c:=\frac{y_{\hat a,c}}{M(c)},\qquad
\lambda_c:=\frac{1}{M(c)},\qquad \beta_c:=\frac{1-c}{M(c)}.
$$
Then
\begin{enumerate}
\item[\textup{(a)}] $g_c\in\mathring W^{n-1}_p[0,1]$, $\|g_c^{(n-1)}\|_p=\|y_c\|_{p'}=1$, $g_c>0$ on $(0,\hat a)$ and $g_c<0$ on $(\hat a,1)$, that is, $\hat a$ is the unique zero of the function $g_c$ on $(0,1)$.
\item[\textup{(b)}] The quadruple $(g_c,y_c,\lambda_c,\beta_c)$ is a normalized first-level solution with parameter $c$ and indices
$$
\ell^+_c:=\lambda_c+\beta_c=\frac{2-c}{M(c)},\qquad \ell^-_c:=\lambda_c-\beta_c=\frac{c}{M(c)},
$$
moreover, $\lambda_{2-c}=\lambda_c$ and $\ell^+_{2-c}=\ell^-_c$.
\end{enumerate}
\end{lemma}

\begin{proof}
(a) By Lemma \ref{lem:interior} $F(\hat a,c)=M(c)>0$ and $g_c(\hat a)=0$, and by Lemma \ref{lem:Fdual}(b) $g_c\in\mathring W^{n-1}_p[0,1]$ and $\|g_c^{(n-1)}\|_p=1$. The equality $\|y_{\hat a,c}\|_{p'}=F(\hat a,c)=M(c)$ implies that $\|y_c\|_{p'}=1$.

The function $y_{\hat a,c}$ has the form
$$
y_{\hat a,c}(x)=\frac{2}{(n-1)!}(\hat a-x)_+^{n-1}+u(x),\qquad u:=-cS_1-\hat u_{\hat a,c}\in\mathcal P_{n-1},
$$
and its leading coefficients on the intervals $[0,\hat a]$ and $[\hat a,1]$ are equal to $(-1)^{n-1}(2-c)/(n-1)!$ and $(-1)^nc/(n-1)!$, respectively, and are nonzero, since $c\in(0,2)$, therefore by Lemma \ref{lem:spline} $S(y_{\hat a,c})\leq n$ and $y_{\hat a,c}\neq0$ a.e. Since $g_c^{(n-1)}=(y_{\hat a,c})_{(p')}/M(c)^{p'-1}$, we have $g_c^{(n-1)}\neq0$ a.e., hence $g_c$ does not vanish identically on any interval, and by Lemma \ref{lem:sub} $S(g_c^{(n-1)})=S(y_{\hat a,c})\leq n$. If $g_c$ had two distinct zeros on $(0,1)$ or kept its sign on both sides of its unique zero $\hat a$, then by Lemma \ref{lem:zeros} we would have $S(g_c^{(n-1)})\geq n+1$. Consequently, $\hat a$ is the unique zero of $g_c$ on $(0,1)$, the function $g_c$ keeps its sign on each of the intervals $(0,\hat a)$, $(\hat a,1)$, and these signs are opposite.

Finally, by Lemma \ref{lem:Fdual}(b)
$$
\int_0^1\bigl(2\chi_{[0,\hat a]}(x)-c\bigr)g_c(x)\,dx=F(\hat a,c)=M(c)>0,
$$
and the function $2\chi_{[0,\hat a]}-c$ is equal to $2-c>0$ on $[0,\hat a]$ and to $-c<0$ on $(\hat a,1]$. If we had $g_c<0$ on $(0,\hat a)$ and $g_c>0$ on $(\hat a,1)$, then the integral would be negative. Thus $g_c>0$ on $(0,\hat a)$ and $g_c<0$ on $(\hat a,1)$.

(b) By item (a) $\sgn g_c=\chi_{[0,\hat a)}-\chi_{(\hat a,1]}$ a.e. Since $S_a^{(n-1)}=(-1)^{n-1}\chi_{[0,a)}$ a.e. and $\hat u_{\hat a,c}^{(n-1)}\equiv0$, we obtain
$$
(-1)^{n-1}y_{\hat a,c}^{(n-1)}=2\chi_{[0,\hat a]}-c=\sgn g_c+(1-c)\ \text{ a.e.},
$$
hence, after dividing by $M(c)$,
$$
y_c^{(n-1)}=(-1)^{n-1}\bigl[\lambda_c\sgn g_c+\beta_c\bigr]\ \text{ a.e.},
$$
that is, equality \eqref{eq:can-ii} holds. Equality \eqref{eq:can-i} follows from the homogeneity of the map $h\mapsto(h)_{(p')}$:
$$
g_c^{(n-1)}=\frac{(y_{\hat a,c})_{(p')}}{M(c)^{p'-1}}=\Bigl(\frac{y_{\hat a,c}}{M(c)}\Bigr)_{(p')}=(y_c)_{(p')}.
$$
By item (a) the set $\{g_c=0\}$ has measure zero, and since $S_{\hat a}\in W^{n-1}_\infty[0,1]$, we have $y_c\in W^{n-1}_\infty[0,1]$. Further, the inequality $|\beta_c|<\lambda_c$ is equivalent to the inequality $|1-c|<1$, which holds for all $c\in(0,2)$. Thus, taking into account that $g_c\in\mathring W^{n-1}_p[0,1]$, $\|y_c\|_{p'}=1$ and $g_c>0$ near the point $0$, we obtain that $(g_c,y_c,\lambda_c,\beta_c)$ is a normalized solution, and by item (a) its level is equal to $S(g_c)=1$, its parameter is equal to $1-\beta_c/\lambda_c=c$, and the formulas for the indices follow from the definitions of $\lambda_c$ and $\beta_c$.

Finally, taking the minimum over $a\in[0,1]$ in the equality $F(1-a,2-c)=F(a,c)$ of Lemma \ref{lem:mirror}, we obtain that $M(2-c)=M(c)$, hence $\lambda_{2-c}=\lambda_c$ and, consequently, $\ell^+_{2-c}=(2-(2-c))\lambda_{2-c}=c\lambda_c=\ell^-_c$.
\end{proof}

\begin{remark}
The numbers $\lambda_c$, $\beta_c$ and $\ell^{\pm}_c$ depend only on $c$, whereas the functions $g_c$, $y_c$, generally speaking, also depend on the choice of the minimum point $\hat a$.
\end{remark}

Note that $\Lambda_{n,0,p,\infty}>0$, since for $a\in(0,1)$ the function $S_a$ is not a polynomial and $A_{n,0,p}(a)>0$. Define
$$
\hat\lambda:=\frac{1}{2\Lambda_{n,0,p,\infty}},
$$
so that $\Lambda^{-1}\leq\hat\lambda$ by inequality \eqref{eq:lower}. For $a\in[0,1]$ we denote by $\hat u_a$ the element of best approximation to the function $2S_a$ in the space $\mathcal P_{n-1}$, that is,
$$
\|2S_a-\hat u_a\|_{p'}=\inf\limits_{u\in\mathcal P_{n-1}}\|2S_a-u\|_{p'}=2A_{n,0,p}(a).
$$

\begin{lemma}\label{lem:natural}
For any $c\in(0,2)$ we have $M(c)\leq2\Lambda_{n,0,p,\infty}$, that is, $\lambda_c\geq\hat\lambda$.
\end{lemma}

\begin{proof}
For $a\in[0,1]$ define $\gamma(a):=(-1)^{n-1}\hat u_a^{(n-1)}$. Since $\hat u_a\in\mathcal P_{n-1}$, $\gamma(a)$ is a constant. Moreover, since $(-1)^{n-1}S_1^{(n-1)}=1$, we have $\hat u_a-\gamma(a)S_1\in\mathcal P_{n-2}$. For any $u\in\mathcal P_{n-2}$ the polynomial $\gamma(a)S_1+u$ belongs to $\mathcal P_{n-1}$, therefore by the definition of $\hat u_a$
$$
\|2S_a-\gamma(a)S_1-u\|_{p'}\geq\|2S_a-\hat u_a\|_{p'},
$$
and equality is attained for $u=\hat u_a-\gamma(a)S_1$. Hence
$$
F(a,\gamma(a))=\|2S_a-\hat u_a\|_{p'}=2A_{n,0,p}(a).
$$
The function $\gamma$ is continuous on $[0,1]$ as a composition of continuous maps, namely, the map $a\mapsto2S_a$ with values in $L_{p'}[0,1]$, the metric projection onto the finite-dimensional subspace $\mathcal P_{n-1}$ (see \cite[Ch.~II, Theorem 5.4]{Singer}) and the linear map $u\mapsto(-1)^{n-1}u^{(n-1)}$ on the finite-dimensional space $\mathcal P_{n-1}$. It follows from $S_0\equiv0$ that $\hat u_0\equiv0$ and $\gamma(0)=0$, and from $2S_1\in\mathcal P_{n-1}$ that $\hat u_1=2S_1$ and $\gamma(1)=2$. By the intermediate value theorem, for any $c\in(0,2)$ there exists $a\in(0,1)$ with $\gamma(a)=c$, and then
$$
M(c)\leq F(a,c)=2A_{n,0,p}(a)\leq2\Lambda_{n,0,p,\infty}.
$$
\end{proof}

Define $\ell_0:=1/\|E(S_1)\|_{p'}$. The simplest normalized solution of the canonical system is the zero-level solution constructed from the polynomial $E(S_1)$.

\begin{lemma}\label{prop:zero}
Define $y_0:=\ell_0\,E(S_1)$ and
$$
g_0(x):=\int_0^x\frac{(x-t)^{n-2}}{(n-2)!}\,(y_0(t))_{(p')}\,dt.
$$
Then $g_0\in\mathring W^{n-1}_p[0,1]$, $g_0>0$ on $(0,1)$, $\|y_0\|_{p'}=\|g_0^{(n-1)}\|_p=1$, $\int_0^1g_0(x)\,dx=\|E(S_1)\|_{p'}$ and the quadruple $(g_0,y_0,\ell_0,0)$ is a normalized zero-level solution with indices $\ell^{\pm}=\ell_0$.
\end{lemma}

\begin{proof}
By Lemma \ref{lem:dual} applied to the function $\omega\equiv1$ and the space $\mathcal P_{n-2}$, we have $\|E(S_1)\|_{p'}=\sup\limits_{g\in\mathcal W}\int_0^1g(x)\,dx$ and the supremum is attained at the function
$$
\frac{1}{\|E(S_1)\|_{p'}^{p'-1}}\int_0^x\frac{(x-t)^{n-2}}{(n-2)!}\,\bigl(E(S_1)\bigr)_{(p')}(t)\,dt=g_0(x),
$$
which belongs to $\mathring W^{n-1}_p[0,1]$ and satisfies $\|g_0^{(n-1)}\|_p=1$. Hence $\int_0^1g_0(x)\,dx=\|E(S_1)\|_{p'}$, and by the definition of $\ell_0$ we have $\|y_0\|_{p'}=\ell_0\|E(S_1)\|_{p'}=1$. Note that equality \eqref{eq:can-i} holds by construction.

Since $\sgn g_0^{(n-1)}=\sgn E(S_1)$, by Lemmas \ref{lem:sub}, \ref{lem:step} and \ref{lem:eY} $S(g_0^{(n-1)})=n-1$, and by Corollary \ref{cor:chain}(a) $S(g_0)=0$. Since $E(S_1)(0)>0$, we have $g_0>0$ near the point $0$ and, consequently, $g_0\geq0$ on $[0,1]$. The function $g_0$ does not vanish identically on any interval, since $g_0^{(n-1)}\neq0$ a.e., and if it vanished at a point $z\in(0,1)$, then by Lemma \ref{lem:zeros} with $l=1$ we would have $S(g_0^{(n-1)})\geq n+1$, since the signs of $g_0$ on both sides of $z$ are the same. Thus $g_0>0$ on $(0,1)$.

Equality \eqref{eq:can-ii} with $\lambda=\ell_0$ and $\beta=0$ is verified directly. Since $\hat v\in\mathcal P_{n-2}$, we have
$$
(-1)^{n-1}y_0^{(n-1)}=(-1)^{n-1}\ell_0S_1^{(n-1)}=\ell_0=\ell_0\sgn g_0+0\ \text{ a.e.}
$$
Thus the quadruple $(g_0,y_0,\ell_0,0)$ is a solution of the canonical system with $g_0\in\mathring W^{n-1}_p[0,1]$, $\|y_0\|_{p'}=1$, $|\beta|=0<\ell_0$ and $g_0>0$ near the point $0$, that is, a normalized solution of level $S(g_0)=0$ with indices $\ell^{\pm}=\ell_0$.
\end{proof}

\begin{lemma}\label{prop:limits}
The functions $M(c)$ and $\ell^{\pm}_c$ are continuous on $(0,2)$, and
$$
\lim_{c\to0+0}\ell^-_c=\lim_{c\to2-0}\ell^+_c=\ell_0 .
$$
\end{lemma}

\begin{proof}
The distance to a subspace satisfies the Lipschitz condition with constant $1$ (see \cite[Ch.~I, Theorem 6.5]{Singer}), therefore for any $a\in[0,1]$ and $c_1,c_2\in(0,2)$ we have
$$
|F(a,c_1)-F(a,c_2)|\leq\|(c_1-c_2)S_1\|_{p'}=\|S_1\|_{p'}\,|c_1-c_2|,
$$
hence, taking the minimum over $a$ in the inequality $F(a,c_1)\leq F(a,c_2)+\|S_1\|_{p'}\,|c_1-c_2|$, we obtain $M(c_1)\leq M(c_2)+\|S_1\|_{p'}\,|c_1-c_2|$, and by symmetry in $c_1$ and $c_2$ the inequality $|M(c_1)-M(c_2)|\leq\|S_1\|_{p'}\,|c_1-c_2|$ also holds. Thus the function $M$ is continuous, and so are the functions $\ell^{\pm}_c$, since $M>0$ on $(0,2)$. By Lemma \ref{prop:Bc}(b) $\ell^+_{2-c}=\ell^-_c$, therefore it suffices to prove that $\ell^-_c=c/M(c)\to\ell_0$ as $c\to0+0$, that is, that $M(c)/c\to\|E(S_1)\|_{p'}$.

Let $c\in(0,2)$ and let $\hat a=\hat a(c)$ be a minimum point of the function $F(\,\cdot\,,c)$. By Lemma \ref{lem:envelope}(b) with $a=0$ and $b=\hat a$ we have
$$
2\int_0^{\hat a}g_{0,c}(x)\,dx\leq F(\hat a,c)-F(0,c)\leq2\int_0^{\hat a}g_{\hat a,c}(x)\,dx.
$$
By Lemma \ref{lem:Fdual}(a) $y_{0,c}=-cE(S_1)$ and $F(0,c)=c\|E(S_1)\|_{p'}$, therefore $g_{0,c}=-g_0$, where $g_0$ is the function defined in Lemma \ref{prop:zero}. Consequently, since $M(c)=F(\hat a,c)\leq F(0,c)$, after dividing by $c$ we obtain
$$
\|E(S_1)\|_{p'}-\frac{2}{c}\int_0^{\hat a}g_0(x)\,dx\leq\frac{M(c)}{c}\leq\|E(S_1)\|_{p'},
$$
and it suffices to show that $\int_0^{\hat a}g_0(x)\,dx=o(c)$ as $c\to0+0$.

Since $g_0^{(n-1)}=(y_0)_{(p')}$ is a bounded function, we have
$$
\int_0^{\hat a}g_0(x)\,dx\leq\frac{D_0}{n!}\,\hat a^n,
$$
where $D_0:=\|y_0\|_\infty^{p'-1}$, therefore it suffices to verify that $\hat a^n/c\to0$.

For any $a\in(0,1]$ and $u\in\mathcal P_{n-2}$, discarding the integral over the interval $[a,1]$ and making the change of variable $t=as$, we obtain
\begin{multline*}
\|S_a-u\|_{p'}^{p'}\geq\int_0^a\Bigl|\frac{(a-t)^{n-1}}{(n-1)!}-u(t)\Bigr|^{p'}dt\\
=a^{(n-1)p'+1}\int_0^1\Bigl|\frac{(1-s)^{n-1}}{(n-1)!}-\tilde u(s)\Bigr|^{p'}ds\geq a^{(n-1)p'+1}\|E(S_1)\|_{p'}^{p'},
\end{multline*}
where $\tilde u(s):=a^{-(n-1)}u(as)\in\mathcal P_{n-2}$, and the last inequality follows from the definition of $E(S_1)$. By the definition of $F(a,c)$ and the triangle inequality
$$
F(a,c)\geq2\inf_{u\in\mathcal P_{n-2}}\|S_a-u\|_{p'}-c\|S_1\|_{p'}\geq2a^{\,n-1+1/p'}\|E(S_1)\|_{p'}-c\|S_1\|_{p'}.
$$
Setting $a=\hat a$ and taking into account that $F(\hat a,c)=M(c)\leq c\|E(S_1)\|_{p'}$, we obtain
$$
2\hat a^{\,n-1+1/p'}\|E(S_1)\|_{p'}\leq M(c)+c\|S_1\|_{p'}\leq c\bigl(\|E(S_1)\|_{p'}+\|S_1\|_{p'}\bigr).
$$
Consequently, $\hat a(c)\to0$ as $c\to0+0$ and $\hat a^n/c=\hat a^{1/p}\cdot\hat a^{\,n-1+1/p'}/c\to0$ as $c\to0+0$.
\end{proof}

\section{Comparison theorems}\label{sec:cone}

For two normalized solutions $(g_1,y_1,\lambda_1,\beta_1)$ and $(g_2,y_2,\lambda_2,\beta_2)$ of levels $N_1$, $N_2$ with indices $\ell^{\pm}_1$, $\ell^{\pm}_2$ define
\begin{equation}\label{eq:vwK}
\begin{gathered}
v:=g_1-g_2,\qquad w:=y_1-y_2,\qquad K:=(-1)^{n-1}w^{(n-1)},\\
\nu:=\bigl|\{x\in\{0,1\}:\ w(x)=0\}\bigr|,
\end{gathered}
\end{equation}
where $v\in\mathring W^{n-1}_p[0,1]$, $w\in W^{n-1}_\infty[0,1]$ and $\nu\in\{0,1,2\}$. The following statement holds.

\begin{lemma}\label{lem:count}
Let $(g_1,y_1,\lambda_1,\beta_1)$ and $(g_2,y_2,\lambda_2,\beta_2)$ be normalized solutions of levels $N_1$, $N_2$ with indices $\ell^{\pm}_1$, $\ell^{\pm}_2$. Then
\begin{enumerate}
\item[\textup{(a)}] A.e. on $[0,1]$ we have
\begin{equation}\label{eq:cap}
K=\begin{cases}
\ell^+_1-\ell^+_2 & \text{on } \{g_1>0\}\cap\{g_2>0\},\\
\ell^-_2-\ell^-_1 & \text{on } \{g_1<0\}\cap\{g_2<0\},\\
\ell^+_1+\ell^-_2>0 & \text{on } \{g_1>0\}\cap\{g_2<0\},\\
-(\ell^-_1+\ell^+_2)<0 & \text{on } \{g_1<0\}\cap\{g_2>0\},
\end{cases}
\end{equation}
and these four sets cover $[0,1]$ up to a set of measure zero.
\item[\textup{(b)}] If $N_1$ and $N_2$ have the same parity, then $\nu=2$, otherwise $\nu=1$.
\item[\textup{(c)}] If $v\not\equiv0$, then
$$
S(v)+n-1\leq S(v^{(n-1)})=S(w)\leq S(K)+n-1-\nu.
$$
\item[\textup{(d)}] If $v\equiv0$, then $g_1=g_2$, $y_1=y_2$ and $K\equiv0$, and if, in addition, $N_1\geq1$, then also $\lambda_1=\lambda_2$ and $\beta_1=\beta_2$, that is, the solutions coincide.
\end{enumerate}
\end{lemma}

\begin{proof}
(a) Equality \eqref{eq:cap} follows from relations \eqref{eq:can2} written for each of the two solutions, and the sets $\{g_i=0\}$ have measure zero by the definition of a solution of the canonical system.

(b) By Lemma \ref{prop:normal}(b) $w(0)=y_1(0)-y_2(0)=0$, and $w(1)=y_1(1)-y_2(1)$ is equal to zero if the numbers $N_1$ and $N_2$ have the same parity, and is equal to $\pm2((n-1)p'+1)^{1/p'}\neq0$ otherwise.

(c) Since $v\in\mathring W^{n-1}_1[0,1]$ and $v\not\equiv0$, by Corollary \ref{cor:chain}(a)
$$
S(v^{(n-1)})\geq S(v)+n-1.
$$
Also, by equality \eqref{eq:can-i} $v^{(n-1)}=(y_1)_{(p')}-(y_2)_{(p')}$, and since the function $x\mapsto(x)_{(p')}$ is strictly increasing, the signs of the functions $v^{(n-1)}$ and $w$ coincide, hence by Lemma \ref{lem:sub} the equality $S(v^{(n-1)})=S(w)$ holds. Moreover, $w\not\equiv0$, since otherwise $v^{(n-1)}\equiv0$ and $v\equiv0$ by the boundary conditions. The function $w$ vanishes at exactly $\nu$ endpoints of the interval, therefore Corollary \ref{cor:chain}(b) gives the inequality $S(w)\leq S(w^{(n-1)})+n-1-\nu$, where $S(w^{(n-1)})=S(K)$ by the definition of the function $K$.

(d) Let $v\equiv0$. Then $g_1=g_2$ and by equality \eqref{eq:can-i}
$$
(y_1)_{(p')}=g_1^{(n-1)}=g_2^{(n-1)}=(y_2)_{(p')},
$$
hence $y_1=y_2$, since the map $x\mapsto(x)_{(p')}$ is one-to-one, and $K\equiv0$. Define $g:=g_1=g_2$. It follows from formula \eqref{eq:cap} that $\ell^+_1=\ell^+_2$ if $|\{g>0\}|>0$, and $\ell^-_1=\ell^-_2$ if $|\{g<0\}|>0$. For $N_1\geq1$ the function $g$ takes values of both signs, therefore $\ell^{\pm}_1=\ell^{\pm}_2$, that is, $\lambda_1=\lambda_2$ and $\beta_1=\beta_2$.
\end{proof}

\begin{lemma}\label{cor:lzero}
Let $(g,y,\lambda,\beta)$ be a normalized solution of level $N\geq1$ with indices $\ell^{\pm}$ and let $\ell_0=1/\|E(S_1)\|_{p'}$. Then $\ell^+>\ell_0$.
\end{lemma}

\begin{proof}
Consider the normalized zero-level solution $(g_0,y_0,\ell_0,0)$ constructed in Lemma \ref{prop:zero}, whose indices are equal to $\ell_0$. Suppose that $\ell^+\leq\ell_0$, and let $v$, $w$, $K$ and $\nu$ be defined by formulas \eqref{eq:vwK} for the solutions $(g,y,\lambda,\beta)$ and $(g_0,y_0,\ell_0,0)$. Since $g_0>0$ a.e., by formula \eqref{eq:cap} $K=\ell^+-\ell_0\leq0$ on $\{g>0\}$ and $K=-(\ell^-+\ell_0)<0$ on $\{g<0\}$, so that $K\leq0$ a.e. and $S(K)=0$. The function $v=g-g_0$ does not vanish identically, since otherwise $g=g_0>0$ on $(0,1)$, contrary to the condition $N\geq1$. Since $\nu\geq1$, Lemma \ref{lem:count}(c) gives
$$
S(v)+n-1\leq S(K)+n-1-\nu\leq n-2,
$$
which is impossible. Consequently, $\ell^+>\ell_0$.
\end{proof}

\begin{theorem}\label{thm:dom}
Let $(g_1,y_1,\lambda_1,\beta_1)$, $(g_2,y_2,\lambda_2,\beta_2)$ be normalized solutions of levels $N_1$, $N_2$ with indices $\ell^{\pm}_1$, $\ell^{\pm}_2$ such that
$$
\ell^+_2\geq\ell^+_1,\qquad \ell^-_2\geq\ell^-_1,
$$
and let $\nu$ be defined by formula \eqref{eq:vwK}. Then either $g_1=g_2$ or $S(g_1-g_2)\leq N_2-\nu$. Moreover, if both inequalities are strict, then $g_1\neq g_2$.
\end{theorem}

\begin{proof}
Let $v$, $w$ and $K$ be defined by formulas \eqref{eq:vwK}. According to formula \eqref{eq:cap},
$$
K=\ell^+_1-\ell^+_2\leq0\ \text{ on }\{g_1>0\}\cap\{g_2>0\},\qquad K=\ell^-_2-\ell^-_1\geq0\ \text{ on }\{g_1<0\}\cap\{g_2<0\},
$$
and on the two remaining sets $\sgn K=-\sgn g_2$. Thus $\sgn K=-\sgn g_2$ a.e. on the set $\{K\neq0\}$, and by Lemma \ref{lem:sub} $S(K)\leq S(-g_2)=S(g_2)=N_2$. If $g_1\neq g_2$, then by Lemma \ref{lem:count}(c) and the inequality just proved
$$
S(v)+n-1\leq S(K)+n-1-\nu\leq N_2+n-1-\nu,
$$
hence $S(v)\leq N_2-\nu$. If both inequalities for the indices are strict, then by formula \eqref{eq:cap} $K\neq0$ a.e., and by Lemma \ref{lem:count}(d) $g_1\neq g_2$.
\end{proof}

\begin{corollary}\label{cor:odd}
Let $(g_1,y_1,\lambda_1,\beta_1)$, $(g_2,y_2,\lambda_2,\beta_2)$ be normalized solutions of levels $N_1$ and $N_2=1$ with indices $\ell^{\pm}_1$, $\ell^{\pm}_2$ such that $N_1$ is odd, $\ell^+_2\geq\ell^+_1$ and $\ell^-_2\geq\ell^-_1$. Then these solutions coincide.
\end{corollary}

\begin{proof}
By Lemma \ref{lem:count}(b) $\nu=2$, so that $N_2-\nu=-1$, and the inequality $S(g_1-g_2)\leq N_2-\nu$ from Theorem \ref{thm:dom} is impossible. Consequently, $g_1=g_2$, and the solutions coincide by Lemma \ref{lem:count}(d).
\end{proof}

\begin{theorem}\label{thm:even}
There do not exist normalized solutions $(g_1,y_1,\lambda_1,\beta_1)$ of even level and $(g_2,y_2,\lambda_2,\beta_2)$ of the first level with indices $\ell^{\pm}_1$, $\ell^{\pm}_2$ for which
$$
\ell^+_2=\ell^+_1\qquad\text{and}\qquad \ell^-_2\geq\ell^-_1.
$$
\end{theorem}

\begin{proof}
Suppose, to the contrary, that such solutions exist, and let $v$, $w$, $K$ and $\nu$ be defined by formulas \eqref{eq:vwK}. By Lemma \ref{prop:normal}(a) the function $g_2$ has a unique zero $a$ on $(0,1)$, with $g_2>0$ on $(0,a)$ and $g_2<0$ on $(a,1)$. Since the level $N_1$ is even, by Lemma \ref{prop:normal}(a) $g_1>0$ near the point $1$, therefore $v=g_1-g_2>0$ near the point $1$ and, in particular, $v\not\equiv0$. Moreover, by Lemma \ref{lem:count}(b) $\nu=1$, since $N_1$ is even and $N_2=1$.

Let us first show that $g_1\geq g_2$ on $[0,1]$. By formula \eqref{eq:cap} we have, a.e., $K=0$ on $(0,a)\cap\{g_1>0\}$, $K<0$ on $(0,a)\cap\{g_1<0\}$, $K>0$ on $(a,1)\cap\{g_1>0\}$ and $K=\ell^-_2-\ell^-_1\geq0$ on $(a,1)\cap\{g_1<0\}$. Thus $K\leq0$ a.e. on $(0,a)$, $K\geq0$ a.e. on $(a,1)$ and, consequently, $S(K)\leq1$. Since $\nu=1$, Lemma \ref{lem:count}(c) gives
$$
S(v)+n-1\leq S(K)+n-2\leq n-1,
$$
hence $S(v)=0$, and since $v$ is continuous and $v>0$ near the point $1$, we have $v\geq0$, that is, $g_1\geq g_2$ on $[0,1]$.

Since on the interval $(0,a)$ we have $g_1\geq g_2>0$ a.e., by formula \eqref{eq:cap} $K=\ell^+_1-\ell^+_2=0$ a.e. on $(0,a)$. Together with the above, this gives $K\geq0$ a.e. on $(0,1)$ and, consequently, $S(K)=0$. Then by Lemma \ref{lem:count}(c)
$$
S(v)+n-1\leq S(K)+n-2=n-2,
$$
that is, $S(v)\leq-1$, which contradicts $S(v)\geq0$.
\end{proof}

Another application of the comparison theorems is the symmetry of first-level spectral solutions.

\begin{theorem}\label{thm:S1}
Let $(g,y,\lambda,\beta)$ be a first-level spectral solution. Then $\beta=0$ and the equality $g(1-x)=-g(x)$ holds for all $x\in[0,1]$.
\end{theorem}

\begin{proof}
By Lemma \ref{prop:normal}(a) the function $g$ has a unique zero $a$ on $(0,1)$, with $g>0$ on $(0,a)$ and $g<0$ on $(a,1)$. By Lemma \ref{lem:sym} applied twice, the quadruple
$$
(\tilde g,\tilde y,\lambda,-\beta):=\bigl(-g(1-\,\cdot\,),\ (-1)^ny(1-\,\cdot\,),\ \lambda,\ -\beta\bigr)
$$
is a solution of the canonical system, with $S(\tilde g)=1$, $\tilde g\in V$, $\|\tilde y\|_{p'}=1$, $|\beta|<\lambda$, and $\tilde g>0$ on $(0,1-a)$ and $\tilde g<0$ on $(1-a,1)$. Thus $(\tilde g,\tilde y,\lambda,-\beta)$ is a first-level spectral solution. Let $v$, $w$, $K$ and $\nu$ be defined by formulas \eqref{eq:vwK} for the solutions $(g,y,\lambda,\beta)$ and $(\tilde g,\tilde y,\lambda,-\beta)$, and suppose, to the contrary, that $v\not\equiv0$. The levels of both solutions are equal to $1$, therefore by Lemma \ref{lem:count}(b) $\nu=2$.

Let us show that $S(v)\geq2$. The function $v$ is continuous, $\int_0^1v(x)\,dx=0$, since $g,\tilde g\in V$, and $v(1-x)=g(1-x)+g(x)=v(x)$. Moreover, $v$ takes values of both signs, since otherwise $v\geq0$ or $v\leq0$ with zero mean, that is, $v\equiv0$. By symmetry there exist points $t_1,t_2\in(0,1/2]$ with $v(t_1)>0$, $v(t_2)<0$ and $v(1-t_1)>0$, $v(1-t_2)<0$. Of the two pairs of symmetric points $\{t_1,1-t_1\}$ and $\{t_2,1-t_2\}$, one lies strictly between the points of the other, therefore by the continuity of $v$ there exist three ordered intervals on which $v$ has strictly alternating signs, that is, $S(v)\geq2$.

By Lemma \ref{lem:count}(c) with $\nu=2$ we have $S(K)\geq S(v)+2\geq4$. On the other hand, by equality \eqref{eq:can-ii} for both solutions
$$
K=\bigl(\lambda\sgn g+\beta\bigr)-\bigl(\lambda\sgn\tilde g-\beta\bigr)=\lambda\bigl(\sgn g-\sgn\tilde g\bigr)+2\beta\ \text{ a.e.}
$$
Define $\tau_1:=\min(a,1-a)$, $\tau_2:=\max(a,1-a)$. On the intervals $(0,\tau_1)$ and $(\tau_2,1)$ we have $\sgn g=\sgn\tilde g$ a.e., and on $(\tau_1,\tau_2)$ the difference $\sgn g-\sgn\tilde g$ is a.e. constant and equal to $\pm2$. Consequently, $K$ coincides a.e. with a step function that is constant on each of the three intervals $(0,\tau_1)$, $(\tau_1,\tau_2)$, $(\tau_2,1)$, hence $S(K)\leq2$. This contradiction shows that $v\equiv0$.

Thus $g=\tilde g$, that is, $g(1-x)=-g(x)$. Finally, by Lemma \ref{lem:count}(d) it follows from $v\equiv0$ and $N=1$ that the solutions coincide, in particular, $\beta=-\beta$, that is, $\beta=0$.
\end{proof}

\section{Proof of the conjecture}\label{sec:main}

Recall that $\hat\lambda=1/(2\Lambda_{n,0,p,\infty})$. By Corollary \ref{cor:pair} one of the extremals $\pm\hat g$ is the first component of a spectral solution $(g,y,\lambda,\beta)$ of some level $N$ with $\lambda=\Lambda^{-1}$, and by Lemma \ref{lem:knots} the zeros of the function $\hat g$ form a configuration $\mathfrak a$ of $N$ knots for which
$$
\inf_{u\in\mathcal P_{n-1}}\|R_{\mathfrak a}-u\|_{p'}=\frac{\Lambda}{2}=\sup_{N\geq1}\ \sup_{0<a_1<\dots<a_N<1}\ \inf_{u\in\mathcal P_{n-1}}\|R_{\mathfrak a}-u\|_{p'},
$$
that is, a configuration at which the supremum in the knot form of the problem (Theorem \ref{thm:knot}) is attained. Thus the level of the spectral solution corresponding to an extremal is the number of knots of the configuration at which this supremum is attained, and the proof of the conjecture reduces to showing that this level is equal to one. This is precisely what the following theorem asserts.

\begin{theorem}\label{thm:level}
Let $(g,y,\lambda,\beta)$ be a normalized solution of level $N\geq2$. Then $\lambda>\hat\lambda$.
\end{theorem}

\begin{proof}
Let $d\in(0,2)$ be the parameter of the solution $(g,y,\lambda,\beta)$ and let $\ell^{\pm}$ be its indices. Then by formulas \eqref{eq:indices} $\ell^+=(2-d)\lambda$ and $\ell^-=d\lambda$. Suppose that $\lambda\leq\hat\lambda$, and consider the normalized first-level solutions $(g_c,y_c,\lambda_c,\beta_c)$, $c\in(0,2)$, constructed in Lemma \ref{prop:Bc}, with indices $\ell^+_c=(2-c)\lambda_c$ and $\ell^-_c=c\lambda_c$. By Lemma \ref{lem:natural} $\lambda_c\geq\hat\lambda\geq\lambda$ for all $c\in(0,2)$, therefore for $c=d$
$$
\ell^+_d=(2-d)\lambda_d\geq(2-d)\lambda=\ell^+,\qquad \ell^-_d=d\lambda_d\geq d\lambda=\ell^-.
$$

If $N$ is odd, then, since $\ell^+_d\geq\ell^+$ and $\ell^-_d\geq\ell^-$, by Corollary \ref{cor:odd} applied to the solutions $(g,y,\lambda,\beta)$ and $(g_d,y_d,\lambda_d,\beta_d)$, these solutions coincide, which contradicts the condition $N\geq2$.

Now let $N$ be even. By Lemma \ref{cor:lzero} $\ell^+>\ell_0$, and by Lemma \ref{prop:limits} the index $\ell^+_c$ depends continuously on $c\in(0,2)$ and $\ell^+_c\to\ell_0<\ell^+$ as $c\to2-0$. Since $\ell^+_d\geq\ell^+$, by the intermediate value theorem there exists $\tilde c\in[d,2)$ such that $\ell^+_{\tilde c}=\ell^+$, and
$$
\ell^-_{\tilde c}=\tilde c\lambda_{\tilde c}\geq d\hat\lambda\geq d\lambda=\ell^- .
$$
Thus $(g_{\tilde c},y_{\tilde c},\lambda_{\tilde c},\beta_{\tilde c})$ is a normalized first-level solution with indices $\ell^+_{\tilde c}=\ell^+$ and $\ell^-_{\tilde c}\geq\ell^-$, which contradicts Theorem \ref{thm:even}.
\end{proof}

Recall that $\hat u_a$ is the element of best approximation to the function $2S_a$ in the space $\mathcal P_{n-1}$, and for $a\in(0,1)$ define
\begin{equation}\label{eq:hat-ga}
\hat y_a:=\frac{2S_a-\hat u_a}{2A_{n,0,p}(a)},\qquad
\hat g_a(x):=\int_0^x\frac{(x-t)^{n-2}}{(n-2)!}\,(\hat y_a(t))_{(p')}\,dt.
\end{equation}
By definition $\|\hat y_a\|_{p'}=1$, $(\hat y_a)_{(p')}\perp\mathcal P_{n-1}$ and $\|\hat g_a^{(n-1)}\|_p=1$ by formula \eqref{eq:norms}, therefore $\hat g_a\in\mathcal V$ by Lemma \ref{lem:jets}. Moreover, by formulas \eqref{eq:dualJ} and \eqref{eq:JS} applied to the function $\omega=2\chi_{[0,a]}-1$ and by the orthogonality $(\hat y_a)_{(p')}\perp\mathcal P_{n-1}$
\begin{multline*}
\int_0^1\bigl(2\chi_{[0,a]}(x)-1\bigr)\hat g_a(x)\,dx=\int_0^1\bigl(2S_a(x)-S_1(x)\bigr)(\hat y_a(x))_{(p')}\,dx\\
=\int_0^1\bigl(2S_a(x)-\hat u_a(x)\bigr)(\hat y_a(x))_{(p')}\,dx=2A_{n,0,p}(a),
\end{multline*}
hence, since $|2\chi_{[0,a]}-1|=1$,
\begin{equation}\label{eq:hat-lower}
\|\hat g_a\|_1\geq2A_{n,0,p}(a).
\end{equation}

\begin{theorem}\label{thm:main}
Let $n\geq2$ and $1<p<\infty$. Then
\begin{enumerate}
\item[\textup{(a)}] The function $A_{n,0,p}$ has a unique maximum point $a=1/2$ on $[0,1]$, and
$$
\Lambda_{n,1,p,1}=2\Lambda_{n,0,p,\infty}=2A_{n,0,p}(1/2)=\frac{2}{(n-1)!}\inf_{u\in\mathcal P_{n-1}}\bigl\|(1/2-x)_+^{n-1}-u\bigr\|_{p'}.
$$
\item[\textup{(b)}] A function $g\in\mathcal V$ with $\|g^{(n-1)}\|_p=1$ is an extremal of problem \eqref{eq:Lsup} if and only if $g=\pm\hat g_{1/2}$, where $(\hat g_{1/2},\hat y_{1/2},\hat\lambda,0)$ is a first-level spectral solution.
\end{enumerate}
\end{theorem}

\begin{proof}
By inequality \eqref{eq:lower} $\Lambda\geq2\Lambda_{n,0,p,\infty}$. Let $\hat g$ be an extremal of problem \eqref{eq:Lsup} with $\|\hat g^{(n-1)}\|_p=1$. Then by Corollary \ref{cor:pair} one of the functions $\pm\hat g$ is the first component of a spectral solution $(g,y,\lambda,\beta)$ of level $N\geq1$, with $\lambda=1/\Lambda\leq\hat\lambda$. By Theorem \ref{thm:level} $N=1$, and by Theorem \ref{thm:S1} $\beta=0$ and $g(1-x)=-g(x)$. By Lemma \ref{prop:normal}(a) the function $g$ has a unique zero on $(0,1)$, which by the odd symmetry is equal to $1/2$, therefore by Lemma \ref{lem:knots} with $\mathfrak a=(1/2)$ we have $y=\lambda(2S_{1/2}-\hat u_{1/2})$ and $2A_{n,0,p}(1/2)=\|2S_{1/2}-\hat u_{1/2}\|_{p'}=1/\lambda=\Lambda$. Consequently,
$$
\Lambda=2A_{n,0,p}(1/2)\leq2\Lambda_{n,0,p,\infty}\leq\Lambda,
$$
hence $\Lambda=2\Lambda_{n,0,p,\infty}=2A_{n,0,p}(1/2)$, $\lambda=\hat\lambda$, $y=\hat y_{1/2}$ and $1/2$ is a maximum point of the function $A_{n,0,p}(a)$, and the last equality in item (a) follows from the definitions of $A_{n,0,p}$ and $S_{1/2}$.

By equality \eqref{eq:can-i} $g^{(n-1)}=(y)_{(p')}=(\hat y_{1/2})_{(p')}=\hat g_{1/2}^{(n-1)}$, and both functions $g$ and $\hat g_{1/2}$ vanish at the point $0$ together with their derivatives up to order $n-2$, therefore $g=\hat g_{1/2}$. Thus any extremal of problem \eqref{eq:Lsup} with $\|\hat g^{(n-1)}\|_p=1$ is equal to $\pm\hat g_{1/2}$, and the quadruple $(\hat g_{1/2},\hat y_{1/2},\hat\lambda,0)$ is a first-level spectral solution. Conversely, $\hat g_{1/2}\in\mathcal V$ and by inequality \eqref{eq:hat-lower} $\|\hat g_{1/2}\|_1\geq2A_{n,0,p}(1/2)=\Lambda$, so that the functions $\pm\hat g_{1/2}$ are extremals, and item (b) is proved.

Finally, let the function $A_{n,0,p}(a)$ attain its maximum at a point $a\neq1/2$. Since $A_{n,0,p}(0)=A_{n,0,p}(1)=0$, we have $a\in(0,1)$, and then $\|\hat g_a\|_1\geq2A_{n,0,p}(a)=\Lambda$ by inequality \eqref{eq:hat-lower}, that is, the function $\hat g_a$ is an extremal of problem \eqref{eq:Lsup}. Then by item (b) $\hat g_a=\pm\hat g_{1/2}$, hence by formulas \eqref{eq:hat-ga} $\hat y_a=\pm\hat y_{1/2}$, that is, the function $S_a\mp S_{1/2}$ is a polynomial, which is impossible for $a\neq1/2$.
\end{proof}

\begin{corollary}\label{cor:mainf}
Let $n\geq2$ and $1<p<\infty$. Then the extremal of problem \eqref{eq:main-ineq} is unique up to a multiplicative constant, has the form
$$
\hat f(x)=\int_0^x\frac{(x-t)^{n-1}}{(n-1)!}\,\Bigl(\frac{2(1/2-t)_+^{n-1}}{(n-1)!}-\hat u_{1/2}(t)\Bigr)_{(p')}\,dt
$$
and is even with respect to $x=1/2$, that is, $\hat f(x)=\hat f(1-x)$ for all $x\in[0,1]$. Moreover, a function $f\in\mathring W^n_p[0,1]$ is an extremal of the problem
\begin{equation}\label{eq:sup-ineq}
\|f\|_\infty\leq\Lambda_{n,0,p,\infty}\|f^{(n)}\|_p\qquad\forall f\in\mathring W^n_p[0,1]
\end{equation}
if and only if it is an extremal of problem \eqref{eq:main-ineq}.
\end{corollary}

\begin{proof}
Let $\hat f$ be an extremal of problem \eqref{eq:main-ineq} with $\|\hat f^{(n)}\|_p=1$. Then by Lemma \ref{VLamrep} the function $\hat f'$ is an extremal of problem \eqref{eq:Lsup}, and by Theorem \ref{thm:main}(b) $\hat f'=\pm\hat g_{1/2}$, which by formulas \eqref{eq:hat-ga} gives the required representation up to a multiplicative constant. Since by Theorem \ref{thm:S1} the function $\hat g_{1/2}$ is odd with respect to the midpoint of the interval, the boundary conditions $\hat f(0)=\hat f(1)=0$ imply that the function $\hat f$ is even with respect to $x=1/2$.

Further, since $f(0)=f(1)=0$, for any function $f\in\mathring W^n_p[0,1]$ we have
\begin{equation}\label{eq:half-bound}
\|f'\|_1\geq\Bigl|\int_0^{1/2}f'(x)\,dx\Bigr|+\Bigl|\int_{1/2}^1f'(x)\,dx\Bigr|=2|f(1/2)|.
\end{equation}
Since the function $\hat g_{1/2}$ is odd, by Lemma \ref{prop:normal}(a) it is positive on $(0,1/2)$ and negative on $(1/2,1)$, therefore for $\hat f$ inequality \eqref{eq:half-bound} becomes an equality, and by Theorem \ref{thm:main}(a)
$$
2|\hat f(1/2)|=\|\hat f'\|_1=\Lambda\|\hat f^{(n)}\|_p=2\Lambda_{n,0,p,\infty}\|\hat f^{(n)}\|_p,
$$
that is, $\hat f$ is an extremal of problem \eqref{eq:sup-ineq}. Conversely, let $f$ be an extremal of problem \eqref{eq:sup-ineq} with $\|f^{(n)}\|_p=1$. The continuous function $|f|$ attains the value $\Lambda_{n,0,p,\infty}>0$ at some point $a\in(0,1)$, so that $A_{n,0,p}(a)\geq|f(a)|=\Lambda_{n,0,p,\infty}$, and by Theorem \ref{thm:main}(a) $a=1/2$. Then by inequality \eqref{eq:half-bound} $\|f'\|_1\geq2\Lambda_{n,0,p,\infty}=\Lambda$, that is, $f$ is an extremal of problem \eqref{eq:main-ineq}.
\end{proof}

\section{The endpoint cases \texorpdfstring{$p=1$ and $p=\infty$}{p=1 and p=infinity}}\label{sec:corners}

In this section the exponent $p$ is allowed to take the values $1$ and $\infty$. Lemmas \ref{VLamrep} and \ref{lem:jets} are valid for all $1\leq p\leq\infty$, since their proofs (including the proof of Proposition 3 in \cite{GarmSh5}) do not use the condition $1<p<\infty$. Therefore for all such $p$ the map $f\mapsto f^{(n)}$ is a bijection of the space $\mathring W^n_p[0,1]$ onto the set of functions $h\in L_p[0,1]$ orthogonal to $\mathcal P_{n-1}$, and
\begin{equation}\label{eq:fk}
f^{(k)}(x)=\int_0^x\frac{(x-t)^{n-k-1}}{(n-k-1)!}\,f^{(n)}(t)\,dt=\int_0^1S_{n,k}(t,x)f^{(n)}(t)\,dt,\qquad 0\leq k\leq n-1.
\end{equation}

For $h\in L_\infty[0,1]$ and $1\leq s\leq\infty$ define
$$
d_s(h):=\inf_{u\in\mathcal P_{n-1}}\|h-u\|_s.
$$

\begin{lemma}\label{lem:rinf}
For any function $h\in L_\infty[0,1]$ we have $d_s(h)\to d_1(h)$ as $s\to1+0$ and $d_s(h)\to d_\infty(h)$ as $s\to\infty$.
\end{lemma}

\begin{proof}
Since $\|h-u\|_{s_1}\leq\|h-u\|_{s_2}$ for $s_1\leq s_2$ and any $u\in\mathcal P_{n-1}$, the function $s\mapsto d_s(h)$ is nondecreasing on $[1,\infty]$, and both limits exist. By Lebesgue's dominated convergence theorem $\|h-u\|_s\to\|h-u\|_1$ as $s\to1+0$, hence $\lim\limits_{s\to1+0}d_s(h)\leq\|h-u\|_1$, and, taking the infimum over $u$, we obtain $d_s(h)\to d_1(h)$.

Now let $s_j\to\infty$ and let $u_j$ be the element of best approximation to the function $h$ in the space $\mathcal P_{n-1}$ in the norm of $L_{s_j}[0,1]$. Since $\|v\|_s\to\|v\|_\infty$ as $s\to\infty$ for any function $v\in L_\infty[0,1]$, by the theorem in \cite[\S\,1]{Kripke1964} applied in the finite-dimensional space spanned by the function $h$ and $\mathcal P_{n-1}$, passing to a subsequence we may assume that $u_j\to u_\infty$ uniformly on $[0,1]$, where $u_\infty$ is some element of best approximation to the function $h$ in the norm of $L_\infty[0,1]$. Then
$$
\bigl|d_{s_j}(h)-\|h-u_\infty\|_{s_j}\bigr|\leq\|u_j-u_\infty\|_{s_j}\leq\|u_j-u_\infty\|_\infty\to0,
$$
and $\|h-u_\infty\|_{s_j}\to\|h-u_\infty\|_\infty=d_\infty(h)$, hence $d_s(h)\to d_\infty(h)$ as $s\to\infty$.
\end{proof}

\begin{lemma}\label{lem:opnorm}
Let $Y$ be a normed space, let $T\colon L_1[0,1]\to Y$ be a bounded linear operator, and for $1\leq p\leq\infty$ let
$$
\Lambda_p(T):=\sup\bigl\{\|Th\|_Y:\ h\in L_p[0,1],\ h\perp\mathcal P_{n-1},\ \|h\|_p\leq1\bigr\}.
$$
Then the function $p\mapsto\Lambda_p(T)$ is nonincreasing on $[1,\infty]$, and $\Lambda_p(T)\to\Lambda_1(T)$ as $p\to1+0$ and $\Lambda_p(T)\to\Lambda_\infty(T)$ as $p\to\infty$.
\end{lemma}

\begin{proof}
On an interval of length $1$, for $1\leq p_1<p_2\leq\infty$ we have $\|h\|_{p_1}\leq\|h\|_{p_2}$, therefore the supremum in the definition of $\Lambda_{p_2}(T)$ is taken over a narrower set than in the definition of $\Lambda_{p_1}(T)$, and $\Lambda_{p_2}(T)\leq\Lambda_{p_1}(T)$. Consequently, both limits exist, and
$$
\lim_{p\to1+0}\Lambda_p(T)\leq\Lambda_1(T),\qquad\lim_{p\to\infty}\Lambda_p(T)\geq\Lambda_\infty(T),
$$
so that it suffices to prove the reverse inequalities.

The map $u\mapsto\bigl(\int_0^1x^ju(x)\,dx\bigr)_{j=0}^{n-1}$ is an isomorphism of $\mathcal P_{n-1}$ onto $\R^n$, therefore for each function $h\in L_1[0,1]$ there exists a unique polynomial $u_h\in\mathcal P_{n-1}$ for which $h-u_h\perp\mathcal P_{n-1}$, and the map $h\mapsto u_h$ is linear, $u_h=0$ for $h\perp\mathcal P_{n-1}$ and $\|u_h\|_\infty\leq D_n\|h\|_1$ with a constant $D_n$ depending only on $n$.

Let $\varepsilon>0$ and let $h\in L_1[0,1]$ be a function for which $h\perp\mathcal P_{n-1}$, $\|h\|_1\leq1$ and $\|Th\|_Y\geq\Lambda_1(T)-\varepsilon$. For $m\in\mathbb N$ define $h_m:=h\chi_{\{|h|\leq m\}}$ and $\tilde h_m:=h_m-u_{h_m}$. The functions $\tilde h_m$ are bounded and orthogonal to $\mathcal P_{n-1}$, and since $h_m\to h$ in $L_1[0,1]$ as $m\to\infty$, we have $\tilde h_m\to h-u_h=h$ in $L_1[0,1]$. Since $\|\tilde h_m\|_p\to\|\tilde h_m\|_1$ as $p\to1+0$, the inequality $\Lambda_p(T)\|\tilde h_m\|_p\geq\|T\tilde h_m\|_Y$ implies that $\lim\limits_{p\to1+0}\Lambda_p(T)\,\|\tilde h_m\|_1\geq\|T\tilde h_m\|_Y$, and, passing to the limit as $m\to\infty$, we obtain
$$
\lim_{p\to1+0}\Lambda_p(T)\geq\lim_{p\to1+0}\Lambda_p(T)\,\|h\|_1\geq\|Th\|_Y\geq\Lambda_1(T)-\varepsilon,
$$
hence, since $\varepsilon$ is arbitrary, it follows that $\lim\limits_{p\to1+0}\Lambda_p(T)\geq\Lambda_1(T)$.

Now let $\delta>0$, $1<p<\infty$ and let the function $h\in L_p[0,1]$ be such that $h\perp\mathcal P_{n-1}$ and $\|h\|_p\leq1$. Define $h_\delta:=h\chi_{\{|h|\leq1+\delta\}}$ and $\tilde h_\delta:=h_\delta-u_{h_\delta}$. Then
$$
\|h-h_\delta\|_1=\int_{\{|h|>1+\delta\}}|h|\,dx\leq(1+\delta)^{1-p}\int_0^1|h|^p\,dx\leq(1+\delta)^{1-p},
$$
and since $u_h=0$, we have $\|u_{h_\delta}\|_\infty=\|u_{h_\delta-h}\|_\infty\leq D_n(1+\delta)^{1-p}$. Consequently, $\tilde h_\delta\perp\mathcal P_{n-1}$ and
$$
\|\tilde h_\delta\|_\infty\leq1+\delta+D_n(1+\delta)^{1-p},\qquad\|h-\tilde h_\delta\|_1\leq(1+D_n)(1+\delta)^{1-p},
$$
hence
$$
\|Th\|_Y\leq\|T\tilde h_\delta\|_Y+\|T\|\,\|h-\tilde h_\delta\|_1\leq\Lambda_\infty(T)\bigl(1+\delta+D_n(1+\delta)^{1-p}\bigr)+\|T\|(1+D_n)(1+\delta)^{1-p}.
$$
Taking the supremum over $h$ and then passing to the limit as $p\to\infty$, we obtain
$$
\lim_{p\to\infty}\Lambda_p(T)\leq(1+\delta)\Lambda_\infty(T),
$$
and it remains to let $\delta$ tend to zero.
\end{proof}

\begin{corollary}\label{cor:plimits}
For all $0\leq k\leq n-1$, $1\leq q\leq\infty$ and $a\in[0,1]$ the functions $p\mapsto\Lambda_{n,k,p,q}$ and $p\mapsto A_{n,k,p}(a)$ are nonincreasing on $[1,\infty]$, and
$$
\lim_{p\to1+0}\Lambda_{n,k,p,q}=\Lambda_{n,k,1,q},\qquad\lim_{p\to\infty}\Lambda_{n,k,p,q}=\Lambda_{n,k,\infty,q},
$$
$$
\lim_{p\to1+0}A_{n,k,p}(a)=A_{n,k,1}(a),\qquad\lim_{p\to\infty}A_{n,k,p}(a)=A_{n,k,\infty}(a).
$$
\end{corollary}

\begin{proof}
The operator
$$
T_kh(x):=\int_0^x\frac{(x-t)^{n-k-1}}{(n-k-1)!}\,h(t)\,dt
$$
satisfies the estimate $\|T_kh\|_\infty\leq\|h\|_1/(n-k-1)!$, therefore it is bounded as an operator from $L_1[0,1]$ to $L_q[0,1]$, and the functional $h\mapsto(T_kh)(a)$ is bounded on $L_1[0,1]$. By formula \eqref{eq:fk} the constant $\Lambda_{n,k,p,q}$ coincides with the quantity $\Lambda_p(T_k)$ for $Y=L_q[0,1]$, and $A_{n,k,p}(a)$ coincides with the quantity $\Lambda_p$ for the functional $h\mapsto(T_kh)(a)$ with $Y=\R$, and it remains to apply Lemma \ref{lem:opnorm}.
\end{proof}

The cases $p=1$ and $p=\infty$ of representation \eqref{eq:A-repr} were obtained in \cite{GarmSh5} by passing to the limit, and the justification of this passage is contained in the following statement.

\begin{corollary}\label{cor:repr-ends}
Representation \eqref{eq:A-repr} also holds for $p=1$ and $p=\infty$, that is, for all $0\leq k\leq n-1$ and $a\in[0,1]$
$$
A_{n,k,1}(a)=\inf_{u\in\mathcal P_{n-1}}\bigl\|S_{n,k}(\,\cdot\,,a)-u\bigr\|_\infty,\qquad
A_{n,k,\infty}(a)=\inf_{u\in\mathcal P_{n-1}}\bigl\|S_{n,k}(\,\cdot\,,a)-u\bigr\|_1.
$$
\end{corollary}

\begin{proof}
For $1<s<\infty$ representation \eqref{eq:A-repr} means that
$$
A_{n,k,s}(a)=d_{s'}\bigl(S_{n,k}(\,\cdot\,,a)\bigr),
$$
and it remains to pass to the limit in this equality as $s\to1+0$ and as $s\to\infty$, applying Corollary \ref{cor:plimits} to the left-hand side and Lemma \ref{lem:rinf} to the right-hand side.
\end{proof}

\begin{theorem}\label{thm:corners}
Let $p\in\{1,\infty\}$. Then the function $A_{n,0,p}$ attains its maximum on the interval $[0,1]$ at the point $a=1/2$ and
$$
\Lambda_{n,1,p,1}=2\Lambda_{n,0,p,\infty}=2A_{n,0,p}(1/2).
$$
\end{theorem}

\begin{proof}
It follows from Theorem \ref{thm:main} that for all $1<s<\infty$ and $a\in[0,1]$ the inequality $A_{n,0,s}(a)\leq A_{n,0,s}(1/2)$ and the equality $\Lambda_{n,1,s,1}=2A_{n,0,s}(1/2)$ hold. Passing to the limit in these relations as $s\to p$, by Corollary \ref{cor:plimits} we obtain $A_{n,0,p}(a)\leq A_{n,0,p}(1/2)$ for all $a\in[0,1]$, that is, $\Lambda_{n,0,p,\infty}=A_{n,0,p}(1/2)$, and $\Lambda_{n,1,p,1}=2A_{n,0,p}(1/2)$.
\end{proof}

Denote by $U_n$ the Chebyshev polynomial of the second kind of degree $n$ and by $V_n$ the Peano kernel
$$
V_n(x):=\frac{(-1)^n}{(n-1)!}\int_{-1}^x(x-t)^{n-1}\sgn U_n(t)\,dt,\qquad x\in[-1,1].
$$
It was shown in \cite{KazimirovSheipak2024,KazimirovSheipak2025} that the equality $A_{n,0,\infty}(a)=2^{-n}V_n(2a-1)$ holds for all $a\in[0,1]$ (see \cite[Theorem 2]{KazimirovSheipak2024}, \cite[Theorems 4, 6 and 7]{KazimirovSheipak2025}), and the function $V_n$ is even, positive on $(-1,1)$ and strictly increasing on $[-1,0]$ (see \cite[Theorem 1]{FiedlerJurkat1983}). Consequently, the point $a=1/2$ is the unique maximum point of the function $A_{n,0,\infty}$ and $\Lambda_{n,0,\infty,\infty}=2^{-n}V_n(0)$, hence by Theorem \ref{thm:corners}
$$
\Lambda_{n,1,\infty,1}=2^{1-n}V_n(0),
$$
and the function $v_n(x):=V_n(2x-1)$ is even with respect to $x=1/2$, strictly increasing on $[0,1/2]$ and is an extremal of problem \eqref{eq:sup-ineq} for $p=\infty$ (see also \cite{Kazimirov2026}).

\begin{theorem}\label{thm:pinf}
The extremal of problem \eqref{eq:sup-ineq} for $p=\infty$ is unique up to a multiplicative constant and is also an extremal of problem \eqref{eq:main-ineq}.
\end{theorem}

\begin{proof}
Let $u$ be the polynomial of best approximation to the function $S_{1/2}$ in the space $\mathcal P_{n-1}$ in the norm of $L_1[0,1]$. Then $\|S_{1/2}-u\|_1=\Lambda_{n,0,\infty,\infty}$ by Corollary \ref{cor:repr-ends} and $\sgn(S_{1/2}-u)=\pm\sgn U_n(2x-1)$ a.e. by \cite[Theorem 6 and Corollary 1]{KazimirovSheipak2025}. By formula \eqref{eq:fk} and the orthogonality $f^{(n)}\perp\mathcal P_{n-1}$, for any function $f\in\mathring W^n_\infty[0,1]$ we have
\begin{equation}\label{eq:holder-inf}
|f(1/2)|=\Bigl|\int_0^1\bigl(S_{1/2}(x)-u(x)\bigr)f^{(n)}(x)\,dx\Bigr|\leq\Lambda_{n,0,\infty,\infty}\|f^{(n)}\|_\infty,
\end{equation}
and equality is attained if and only if the function $f^{(n)}$ is proportional to $\sgn U_n(2x-1)$, that is, if and only if $f=Cv_n$.

Let $f$ be an extremal of problem \eqref{eq:sup-ineq} for $p=\infty$ and let $\hat a$ be a point at which $|f(\hat a)|=\|f\|_\infty$. Then $\hat a$ is a maximum point of the function $A_{n,0,\infty}$, that is, $\hat a=1/2$, and equality is attained in inequality \eqref{eq:holder-inf}, therefore $f=Cv_n$. Finally, since the function $v_n$ is positive on $(0,1)$, increasing on $[0,1/2]$ and decreasing on $[1/2,1]$, by Theorem \ref{thm:corners}
$$
\|v_n'\|_1=2\|v_n\|_\infty=2\Lambda_{n,0,\infty,\infty}\|v_n^{(n)}\|_\infty=\Lambda_{n,1,\infty,1}\|v_n^{(n)}\|_\infty,
$$
that is, $v_n$ is an extremal of problem \eqref{eq:main-ineq} for $p=\infty$.
\end{proof}

For $p=1$ the sharp constants in inequalities \eqref{eq:main-ineq} and \eqref{eq:sup-ineq} need not be attained in the Sobolev space. However, as noted in \cite{NazarovShcheglova2024,GarmanovaKazimirov2026}, in this case the right-hand sides of these inequalities can be understood in the sense of measures, that is, one can consider functions $f$ satisfying the Dirichlet boundary conditions for which $f^{(n-1)}\in BV[0,1]$, and the norm of $f^{(n)}$ is understood as the total variation of the function $f^{(n-1)}$ on the interval $[0,1]$.

Denote by $\hat u$ the polynomial of best uniform approximation to the function $S_{1/2}$ in the space $\mathcal P_{n-1}$ and define $r(x):=S_{1/2}(x)-\hat u(x)$.

\begin{lemma}\label{lem:alt}
The function $|r|$ attains its maximum at exactly $n+1$ points, namely, at the points $0=x_0<x_1<\dots<x_n=1$, and $r(x_{j+1})=-r(x_j)$ for all $j=0,\dots,n-1$ and $x_j=1-x_{n-j}$ for all $j=0,\dots,n$.
\end{lemma}

\begin{proof}
The polynomial $\hat u$ is unique, and there exist points $x_0<\dots<x_n$ such that $|r(x_j)|=\|r\|_\infty$ and $r(x_{j+1})=-r(x_j)$ (see \cite[Ch.~3, \S\S\,4, 5]{Cheney}). Let us show that the function $|r|$ has no other maximum points.

The function $r(x)$ coincides with the polynomial $(1/2-x)^{n-1}/(n-1)!-\hat u(x)$ on the interval $[0,1/2]$ and with the polynomial $-\hat u(x)$ on the interval $[1/2,1]$. Therefore, if it were constant on one of them, then it would be strictly monotone on the other, which contradicts the equalities $r(x_0)=-r(x_1)=r(x_2)$. Consequently, the function $r$ is not constant on any interval, and to each maximum point of the function $|r|$ on the interval $(0,1)$ there corresponds a sign change of the function $r'$, that is, the number of such points does not exceed $S(r')$. On the other hand, $r^{(n-1)}$ coincides a.e. with a step function with a single jump point, therefore by Corollary \ref{cor:chain}(b) $S(r')\leq n-1$. Consequently, at most $n-1$ of the points $x_0<\dots<x_n$ lie in the interval $(0,1)$, hence $x_0=0$, $x_n=1$ and the function $|r|$ has no other maximum points.

Finally, by the proof of Lemma \ref{lem:mirror} $S_{1/2}(1-x)-(-1)^nS_{1/2}(x)\in\mathcal P_{n-1}$, therefore by the uniqueness of $\hat u$ we have $r(1-x)=(-1)^nr(x)$, hence the set of maximum points of the function $|r|$ is symmetric with respect to the point $1/2$, that is, $x_j=1-x_{n-j}$.
\end{proof}

By the criterion of best uniform approximation (see \cite[Ch.~3, \S\,4]{Cheney}) there exist $\alpha_j>0$, $j=0,\dots,n$, for which the coefficients $c_j:=\alpha_j\sgn r(x_j)$ satisfy the system
\begin{equation}\label{eq:orth}
\sum_{j=0}^nc_jx_j^m=0,\qquad m=0,\dots,n-1,
\end{equation}
and they are uniquely determined by the condition $\sum\limits_{j=0}^n\alpha_j=1$. Define
$$
\hat f(x):=\sum_{j=0}^nc_j\,\frac{(x-x_j)_+^{n-1}}{(n-1)!}.
$$
The function $\hat f^{(n-1)}$ is piecewise constant and has jumps $c_j$ at the points $x_j$, therefore it belongs to $BV[0,1]$ and $\|\hat f^{(n)}\|=\sum\limits_{j=0}^n|c_j|=1$.

\begin{theorem}\label{thm:pone}
The equality
$$
\Lambda_{n,1,1,1}=2\Lambda_{n,0,1,\infty}=2\|S_{1/2}-\hat u\|_\infty
$$
holds, and the function $\hat f$ is an extremal of problems \eqref{eq:main-ineq} and \eqref{eq:sup-ineq} for $p=1$ in the sense of measures and is even with respect to $x=1/2$.
\end{theorem}

\begin{proof}
By Corollary \ref{cor:repr-ends} we have $A_{n,0,1}(1/2)=\|r\|_\infty$, therefore the equality follows from Theorem \ref{thm:corners}. By Lemma \ref{lem:alt} $x_j=1-x_{n-j}$ and $\sgn r(x_j)=(-1)^n\sgn r(x_{n-j})$, therefore the coefficients $(-1)^nc_{n-j}$ also satisfy system \eqref{eq:orth}, and by uniqueness $c_j=(-1)^nc_{n-j}$, hence, as in \cite[Corollary 4]{GarmanovaKazimirov2026}, we obtain $\hat f(x)=\hat f(1-x)$.

By the definition of $\hat f$ we have $\hat f^{(j)}(0)=0$ for $j=0,\dots,n-2$. Moreover, by conditions \eqref{eq:orth} we have $\hat f^{(j)}(1)=0$ for $j=0,\dots,n-2$, that is, the function $\hat f$ satisfies the Dirichlet boundary conditions. The values of the function $\hat f^{(n-1)}$ on the intervals $(x_{j-1},x_j)$, $j=1,\dots,n$, form a sequence with at most $n-1$ sign changes, therefore $S(\hat f^{(n-1)})\leq n-1$, hence for $n\geq3$, by Corollary \ref{cor:chain}(a) applied to the function $\hat f'\in\mathring W^{n-2}_1[0,1]$, we obtain $S(\hat f')\leq1$, and for $n=2$ this inequality coincides with the one already proved. Since the function $\hat f'$ is odd with respect to $x=1/2$, the only sign change occurs at the point $1/2$, that is, the function $\hat f$ is monotone on each of the intervals $[0,1/2]$ and $[1/2,1]$. Consequently, $\|\hat f\|_\infty=|\hat f(1/2)|$ and $\|\hat f'\|_1=2|\hat f(1/2)|$. Finally, by conditions \eqref{eq:orth}
$$
\hat f(1/2)=\sum_{j=0}^nc_jS_{1/2}(x_j)=\sum_{j=0}^nc_jr(x_j)=\|r\|_\infty\sum_{j=0}^n|c_j|=\|r\|_\infty,
$$
and, consequently, $\|\hat f'\|_1=\Lambda_{n,1,1,1}\|\hat f^{(n)}\|$ and $\|\hat f\|_\infty=\Lambda_{n,0,1,\infty}\|\hat f^{(n)}\|$.
\end{proof}

The question of the uniqueness of the extremals of problem \eqref{eq:main-ineq} for $p\in\{1,\infty\}$ and of problem \eqref{eq:sup-ineq} for $p=1$ remains open.


\begin{thebibliography}{99}

\bibitem{NazarovShcheglova2024}
A.~I.~Nazarov, A.~P.~Shcheglova,
\emph{A survey of results on 1D Steklov type inequalities},
Proc. Steklov Inst. Math. \textbf{331} (2025), 134--147.

\bibitem{GarmSh5}
T.~A.~Garmanova, I.~A.~Sheipak,
\emph{Sharp estimates of high-order derivatives in Sobolev spaces},
Moscow Univ. Math. Bull. \textbf{79} (2024), no.~1, 1--10.

\bibitem{Kalyabin2010}
G.~A.~Kalyabin,
\emph{Sharp estimates for derivatives of functions in the Sobolev classes $\mathring W_2^r(-1,1)$},
Proc. Steklov Inst. Math. \textbf{269} (2010), 137--142.

\bibitem{Garmanova2021}
T.~A.~Garmanova,
\emph{Estimates of derivatives in Sobolev spaces in terms of hypergeometric functions},
Math. Notes \textbf{109} (2021), no.~4, 527--533.

\bibitem{GarmanovaSheipak2021}
T.~A.~Garmanova, I.~A.~Sheipak,
\emph{On sharp estimates of even-order derivatives in Sobolev spaces},
Funct. Anal. Appl. \textbf{55} (2021), no.~1, 34--44.

\bibitem{KazimirovSheipak2024}
D.~D.~Kazimirov, I.~A.~Sheipak,
\emph{Exact estimates of functions in Sobolev spaces with uniform norm},
Dokl. Math. \textbf{109} (2024), no.~2, 107--111.

\bibitem{Hindov2025}
R.~Hindov, Sh.~Nitzan, J.-F.~Olsen, E.~Rydhe,
\emph{A sharp higher order Sobolev embedding},
Mathematika \textbf{71} (2025), no.~2, e70012.

\bibitem{GarmanovaKazimirov2026}
T.~A.~Garmanova, D.~D.~Kazimirov,
\emph{Exact constants for embeddings of Sobolev spaces in $L_1$},
Math. Notes \textbf{120} (2026), no.~5, 862--870.

\bibitem{Sheipak2022}
I.~A.~Sheipak,
\emph{Chebyshev-type polynomials arising in Poincar\'e limit inequalities},
Math. Notes \textbf{112} (2022), no.~1, 163--167.

\bibitem{Singer}
I.~Singer,
\emph{Best Approximation in Normed Linear Spaces by Elements of Linear Subspaces},
Springer, Berlin, 1970.

\bibitem{Nikolskii1974} S.~M.~Nikol'skii, \emph{Quadrature Formulas}, Nauka, Moscow, 1974 [in Russian].

\bibitem{Kripke1964}
B.~R.~Kripke,
\emph{Best approximation with respect to nearby norms},
Numer. Math. \textbf{6} (1964), 103--105.

\bibitem{KazimirovSheipak2025}
D.~D.~Kazimirov, I.~A.~Sheipak,
\emph{On sharp uniform estimates of intermediate even-order derivatives in Sobolev spaces},
Math. Notes \textbf{118} (2025), no.~5, 1021--1033.

\bibitem{FiedlerJurkat1983}
H.~Fiedler, W.~B.~Jurkat,
\emph{Best $L^1$-approximation by polynomials},
J. Approx. Theory \textbf{37} (1983), no.~3, 269--292.

\bibitem{Kazimirov2026}
D.~D.~Kazimirov,
\emph{Parity of extremal functions of embedding of Sobolev spaces on an interval with uniform norm and Dirichlet boundary conditions},
Math. Notes \textbf{120} (2026), no.~1, 196--199.

\bibitem{Cheney}
E.~W.~Cheney,
\emph{Introduction to Approximation Theory},
2nd ed., AMS Chelsea Publishing, Providence, RI, 1998.

\end{thebibliography}
\end{document}